\documentclass[acmsmall,screen,nonacm]{acmart}
\AtBeginDocument{}

\usepackage{graphicx}
\usepackage{pdflscape}
\usepackage{tabularx}
\usepackage{array}  
\usepackage{xurl}
\usepackage[printonlyused]{acronym}
\usepackage{hyperref}
\usepackage{longtable}
\usepackage{algorithm}
\usepackage{algpseudocode}
\usepackage{amsthm}
\usepackage{multicol}
\usepackage{tikz}

\renewcommand{\P}{\ensuremath{\mathcal{P}}}
\newcommand{\NP}{\ensuremath{\mathcal{NP}}}

\newcommand{\diverseSet}{\ensuremath{\bar{\mathcal{X}}}}
\newcommand{\coNP}{\ensuremath{\mathrm{co}\text{-}\mathcal{NP}}}
\newcommand{\sharpP}{\ensuremath{\#\mathcal{P}}}
\newcommand{\RP}{\ensuremath{\mathcal{RP}}}
\newcommand{\Xcand
}{\ensuremath{\mathcal{X}_{cand}}}

\copyrightyear{2026}
\acmYear{2026}
\acmDOI{XXXXXXX.XXXXXXX}

\begin{document}

\title{Diversity of Solutions in Mathematical Optimisation}

\newtheorem*{proposition*}{Proposition}

\author{Felix Engelhardt}
\correspondingauthor
\authornote{This research was supported by the Deutsche Forschungsgemeinschaft
(DFG, German Research Foundation) – 2236/2.}
\email{engelhardt@combi.rwth-aachen.de}
\affiliation{%
  \institution{Faculty of Computer Science, RWTH Aachen}
  \city{Aachen}
  \country{Germany}
}
\orcid{0009-0007-7705-4508}

\author{Christina Büsing}
\affiliation{\institution{Faculty of Computer Science, RWTH Aachen}\city{Aachen}\country{Germany}}
\orcid{0000-0002-3394-2788}

\renewcommand{\shortauthors}{Engelhardt $\&$ Büsing}
\begin{abstract}
Diverse high-quality solutions give decision-makers meaningful choices and can improve algorithms, yet research on computing them is scattered across graph theory, constraint programming and satisfiability, mixed-integer programming, evolutionary computation, energy-systems planning and machine learning. This review distinguishes between selecting a diverse subset of an explicit candidate set and generating diverse, cost-bounded solutions when the feasible set is implicit, and compares diversity measures, quality bounds, complexity results and algorithms across communities. Tractability for optimal solutions does not imply tractability for near-optimal ones. Open questions concern approximation, coverage-based diversity and algorithmic uses of diversity, illustrated by guarantees for robust and interdiction problems.\end{abstract}



\maketitle
\section{Introduction}\label{sec:intro}
Consider any mathematical optimisation problem, e.g. the knapsack problem, a nurse rostering problem, or a large \ac{MILP} model of a logistics problem.
We argue that for any algorithm used to solve one of these problems, a desirable property would be to generate not just one, but several high-quality solutions.

The first motivation for that is enabling decision support: Generating multiple high-quality solution alternatives is an alternative to the normative approach of providing a correct/optimal solution given a postulated reality and rationality~\cite{Tsoukias2008}. Tsoukiàs differentiates this approach from prescriptive and constructive approaches to aiding decisions, which seek to unveil preferences and options or to reach a consensus~\cite{Tsoukias2008}.
Similar points have been made by Brill and colleagues~\cite{Brill1979,BrillChangHopkins1982MGA}.
Especially if stakeholders' interests differ, and/or not all preferences are known initially, repeatedly providing sets of meaningfully different high-quality options can lead to such consensus and thus enable better decisions in the real world~\cite{LOMBARDI_2025,Lomardi2025_withPfenninger}.
In line with this, Lau et al. review different mathematical methods for generating meaningfully different high-quality \ac{LP} solutions. They compare these methods by how much of the near-optimal space they capture for comparable computational effort, so that no option that matters to stakeholders is missed~\cite{Lau_2024}.

The second motivation is that models are imperfect. 
Therefore, stakeholders may also want a variety of promising solutions in order to evaluate them with respect to "intangibles" omitted from the model~\cite{Glover2000}. 
If we assume uncertain model inputs, we may also want solutions to be stable to (small) changes in the input. 
Researchers have been studying this under different terms, most commonly sensitivity or post-optimality analysis~\cite{Greenberg1998_PostSolution}, parametric optimisation~\cite{GalGreenberg1997_Sensitivity}, perturbation analysis~\cite{BonnansShapiro2000_Perturbation} and stability analysis~\cite{Sotskov1995_Stability}.
Here, central questions include to what extent the cost of optimal solutions changes, as well as how the optimality of a specific solution or its neighbourhood changes.
In this context, near-optimal solutions and solution spaces constitute a particular neighbourhood, characterised by stakeholders' willingness to deviate from the current model's optimum.
Conceptually, \acp{NOSS} also allow answering different questions. Following Tsoukiàs~\cite{Tsoukias2008}, we can move from the normative "What is the optimal solution?" to the prescriptive "What are the features of good solutions?".
This links to current calls for more explainability in (non-machine-learning) optimisation~\cite{aydin2026}.

The third motivation is that, in some cases, having diverse sets of high-quality solutions can be of interest to improve optimisation algorithms.
Examples include diversity-type criteria for generating/adding sets of cuts that are commonly used in computational \ac{MILP}, e.g. parallelism filters in cut
selection~\cite{Dey2018} or covering cut bundles~\cite{Saharidis2010}.
In \ac{EC}, an archive of diverse high-quality solutions computed by \ac{QD} algorithms can also serve as a set of candidates from which, when conditions change, a solution that still performs well can be selected~\cite{Chatzilygeroudis2021_QD_Review_So}.

Lastly, diversity of solutions is also a topic of interest for structural analysis. At its simplest, this means asking whether the optima of a given problem are unique and, if not, which features they share.
However, what constitutes diversity of solutions is contestable.
In their review on diversity in \ac{OR}~\cite{MARTI2022_review_DO}, Martí et al. cite work by Glover et al.~\cite{Glover1998}, who argue that \emph{diversity is a rather nebulous term with overtones and a vaguely statistical nature}.

\subsection{Research Gap, Contribution, and Outline of This Work}
In this review, we cover \ac{DO} problems, approaches and challenges across different communities.
We focus on discrete and continuous optimisation, e.g. \ac{MILP} and \ac{CP}, and the theory thereof.
We find that, over the last years, there has been a convergent evolution of problems, approaches, and challenges reported.
However, different terminologies and the breadth of possible definitions of \ac{DO} limit exchange between communities\footnote{A similar observation was made by Malaguti et al.~\cite{Malaguti2026_DiverseSolutions}, who note that diversity in optimisation has been studied in "partly disconnected" streams. 
Specifically, in their related-work section, they relate dispersion problems, diverse near-optimal \ac{MILP} solutions and parametrised algorithms on graphs. That section does not cover \ac{MGA}, \ac{SAT}, \ac{CP}, \ac{QD} optimisation or \ac{DPP}.}. 
To counteract this, we provide a unified discussion of these different strands of research.
We find that contextualising these approaches points to a number of open questions of academic interest:
\begin{itemize}
    \item At the intersection of the \ac{MGA} and the computational \ac{MILP} communities, see Subsection~\ref{sec:results:MGA}.
    \item Concerned with approximation, see Subsection~\ref{sec:results:Approx}.
    \item Concerned with representativeness and coverings, see Subsection~\ref{sec:results:Covering}.
    \item Concerned with algorithmic uses of solution diversity, see Subsection~\ref{sec:results:Algorithms}.
\end{itemize}
We illustrate these with two short propositions: Proposition~\ref{thm:cover_apx} shows, by a standard argument, that solution covers yield a priori quality guarantees, and Proposition~\ref{thm:interdiction_bound} illustrates, by an elementary greedy argument, how disjoint solution sets yield bounds for interdiction problems.

From a theoretical perspective, we find that there is a dividing line between problems in terms of the representation of their input. 
On the one hand, we have the \ac{DOP}, where we have to select a most diverse subset from an explicitly given set of candidate solutions.
Here, Martí et al.~\cite{MARTI2022_review_DO} survey discrete diversity and dispersion maximisation, i.e.\ the selection of diverse elements from an explicitly given set, from an \ac{OR} perspective; 
Parreño et al.~\cite{Parreno2021} compare the corresponding diversity measures empirically, and Martí and Martínez-Gavara~\cite{Marti2023_book} provide a tutorial on metaheuristics for these problems. 
In Section~\ref{sec:review_selection}, we discuss the \ac{DOP} and compare different diversity measures proposed in the literature.
We refer to the aforementioned articles for a more detailed discussion of \acp{DOP}.

On the other hand, we position the \ac{CDOP}. Here, the fundamental difference is that the input is given implicitly by a formulation or a polynomial-time oracle.
In Section~\ref{sec:review_computation}, we cover problems that are stated in this manner, and motivate the difference in more detail.
For that, we review literature from \ac{SAT}, graph theory, \ac{EC}, (computational) \ac{MILP}, \ac{MGA}, result diversification in search, \ac{DPP} and optimisation under uncertainty, and  note complexity results for different problem variations.
In Section~\ref{sec:discussion}, we discuss the aforementioned insights that arise from comparing these different results. 
We end with a short conclusion. 
Notably, beyond the already mentioned ones, for many of the fields considered, domain-specific reviews exist.
For example, in \ac{EC}, niching methods~\cite{Li2017_niching} and \ac{QD} optimisation~\cite{Chatzilygeroudis2021_QD_Review_So,QIN2026_QD_Survey} have been surveyed, as have search-result diversification~\cite{Drosou2010_diverseSearchresults} and \ac{DPP}~\cite{Kulesza2012}. We do not attempt to redo their work; instead we contextualise and discuss results from different fields under a common framework. 
Closest in spirit, Basto-Fernandes et al.\ survey diversity-oriented optimisation and propose a taxonomy and an ontology for it~\cite{BastoFernandes2017_DiversitySurvey}. They focus on diversity maintenance in evolutionary, immune-system and swarm-based search and on diversity indices such as the Weitzman and Solow--Polasky measures, and touch on mathematical programming and complexity only in passing; we focus on computing diverse sets of high-quality solutions, including complexity results and \ac{MILP}-based methods.

We classify the reviewed work along five axes: (i) how candidate solutions are given, explicitly (\ac{DOP}) or implicitly by a formulation or oracle (\ac{CDOP}); (ii) how quality is controlled, i.e.\ optimal solutions only, an absolute bound $c_{\max}$, a relative bound $(1+\alpha)\,c_{opt}$, a trade-off with diversity, or not at all; (iii) the diversity criterion, i.e.\ sums or minima of pairwise distances, coverage, frequencies or
entropy, determinants, or disjointness; (iv) whether solutions must be pairwise distinct; and (v) the type of result, i.e.\ hardness, exact polynomial-time, fixed-parameter tractable, approximation or bi-criteria, convergence, or empirical evidence only. Table~\ref{tab:diversity-results} gives the diversity criterion and the type of result for each strand, states the quality requirement where it restricts a result, and marks results that allow repeated
solutions by~$^{\dagger}$.

\subsection{Scope and Methodology of the Review}
This article is a critical review in the sense of Grant and Booth~\cite{GrantBooth2009}: its aim is to identify and contrast the main problem formulations, diversity notions and algorithmic results across communities, not to enumerate all publications. 
A systematic review based on predefined search queries would not capture this literature, because the strands we cover share no common terminology: the same object appears as diverse solutions, alternatives, near-optimal feasible spaces, dispersion, quality diversity, solution pools, finite adaptability or result diversification. 
The literature base was assembled from the authors' research on optimisation under uncertainty, near-optimal transformational pathways, complexity in combinatorial optimisation, and explainability, as well as conversations with experts from other fields. The scope was then extended by backward and forward citation searching~\cite{Wohlin2014} from seed works in each strand. 
We include works that (i) concern discrete and continuous optimisation problems, (ii) ask for a set of two or more solutions, (iii) evaluate the set by a diversity or representation criterion, and contribute (iv) a model, algorithm or complexity result.

We explicitly exclude works whose main contribution consists of applying a \ac{DO} method to a (real-world) problem in detail, unless they also offer methodological contributions.
We also exclude two specific fields. 
First, if the dimensionality of features of interest is small, Pareto fronts are a natural way to represent trade-offs between multiple objectives.
We will not cover this, nor \ac{MOO} in general, as this is a broad field of research in itself, see e.g. the recent review by Ehrgott et al.~\cite{Ehergott2026_MMO_Review}. 
 We make one exception for a line of \ac{MOO} research that is particularly closely related: Sayın~\cite{Sayin2000} assesses discrete representations\footnote{For further reading, we refer to Faulkenberg and Wiecek, who survey quality measures for representations~\cite{Faulkenberg2010_Representations}.} of efficient sets by their \emph{coverage} (the largest distance from an efficient point to its nearest representative), \emph{uniformity} (the smallest distance between two representatives) and \emph{cardinality}, i.e.\ the cover, \emph{MaxMin} and size criteria we discuss in Sections~\ref{sec:review_selection} and~\ref{sec:results:Covering}.
Second, we consider diversity within search heuristics only where it serves to generate multiple solutions (Section~\ref{sec:Evolutionary}). We do not review the use of population diversity to prevent premature convergence in \ac{EC}~\cite{Squillero2016_Diversity,Pandey2014_PrematureConvergence} or the balance
between diversification and intensification, or exploration and exploitation, in metaheuristics~\cite{BlumRoli2003_Metaheuristics,Crepinsek2013_ExplorationExploitation}; both are large areas of research in themselves.
The review covers work up to December 2026.

\section{Selecting Diverse Solution Sets}\label{sec:review_selection}
Let us assume we are interested in some optimisation problem $P$, the solutions of which can be represented as a vector of continuous and integer variables $x \in \mathcal{X}$, where $\mathcal{X} \subseteq \mathbb{R}^n\times \mathbb{Z}^m$ is the set of feasible solutions. This rather broad definition encompasses, for example, quadratic and mixed-integer programming. 
Let us further assume that we already know a set of solutions $\mathcal{X}_{cand} \subseteq \mathcal{X}$ of interest. For many applications we may want to select a diverse subset thereof:

\begin{definition}[\acf{DOP}]
    Given
    \begin{itemize}
            \item a desired cardinality $k$\footnote{Some authors use $r$ for cardinality as well; we use $k$ throughout this work for the sake of readability. Instead, we use $r$ to denote the resolution of covers, see Definition~\ref{def_cover}.}$ \in \mathbb{N}^{\ge2}$

        \item an explicitly given set of candidate solutions $\mathcal{X}_{cand} \subseteq \mathbb{R}^n\times \mathbb{Z}^m$, $\lvert \mathcal{X}_{cand} \rvert \ge k$,
        \item a set-level diversity functional $D: \mathcal{P}(\mathcal{X}_{cand}) \to \mathbb{R}_{\ge0}$, 
    \end{itemize}
    find
    \begin{itemize}
        \item a subset $\diverseSet \subseteq \mathcal{X}_{cand}$  with cardinality $|\diverseSet| = k$ that maximises $D(\diverseSet)$
    \end{itemize}
\end{definition}

Clearly, the complexity of this problem depends on multiple factors: the size of $\Xcand$ and $k$, whether $\Xcand$ has any particular structure, and how specifically $D$ is chosen.
Parreño et al. discuss different ways of measuring diversity in the context of \ac{CO}~\cite{Parreno2021}, which all generalise to the definition above, and the distance measures below. 
We additionally include the mean pairwise distance \emph{MeanSum}~\cite{MARTI2022_review_DO}, as this might be of interest in cases where the cardinality $k$ of the desired solution set is variable.

\begin{definition}[Diversity of a Solution Set]
    \label{def:distance}
    Given
    \begin{itemize}
        \item a finite set of solutions $\diverseSet \subseteq\mathcal{X}$.
    \end{itemize}
    We can measure the diversity of $\diverseSet$ by either
    \begin{itemize}
        \item $D_{\Sigma}(\diverseSet) = 
        \sum_{x_i,x_j \in \diverseSet,~i < j} d(x_i,x_j)$ (\emph{MaxSum} / sum of pairwise distances),
        
        \item $D_{\mathbb{E}}(\diverseSet) = 
        \frac{2}{\lvert \diverseSet \rvert (\lvert \diverseSet \rvert - 1)}  \sum_{x_i,x_j \in \diverseSet,~i < j} d(x_i,x_j) $ (\emph{MeanSum} / mean pairwise distance),
        
        \item $D_{\min}(\diverseSet) = 
        \min_{x_i,x_j \in \diverseSet,~i < j} d(x_i,x_j)$ (\emph{MaxMin} / minimum pairwise distance),
        
        \item $D_{\min\Sigma}(\diverseSet) = 
        \min_{x_i \in \diverseSet}\sum_{x_j \in \diverseSet : i \neq j} d(x_i,x_j)$ (\emph{MaxMinSum} / minimum element distance sum).
    \end{itemize}
\end{definition}
where capital $D$ always indicates set--level diversity measures, and $d$ is a metric on $\mathcal{X}$.
\footnote{Although $\mathbb{R}^n\times\mathbb{Z}^m$ is not a vector space over $\mathbb{R}$, it is a subset of $\mathbb{R}^{n+m}$. Thus every norm $\lVert\cdot\rVert$ on $\mathbb{R}^{n+m}$ induces a (translation-invariant) metric $d(x,y)=\lVert x-y\rVert$ on it; for binary vectors, the Hamming distance coincides with the metric induced by the $\ell_1$-norm. Unless stated otherwise, we use such norm-induced metrics; Definition~\ref{def:distance} itself only requires $d$ to be a metric on $\mathcal{X}$, e.g.\ a distance defined directly on combinatorial structures such as shortest paths. Distances between mixed-integer solutions are routinely measured this way; for instance, Paat et al.~\cite{Paat2020} bound the $\ell_\infty$-distance between optimal solutions of mixed-integer programs that differ only in their integrality constraints.}

Note that for fixed cardinality, \emph{MeanSum} and \emph{MaxSum} are equivalent, as the scaling factor is constant. 
For binary solutions and the Hamming distance, \emph{MaxSum} depends only on how often each variable is set to one: if $t_\ell$ denotes the number of solutions in $\diverseSet$ with $x_\ell=1$, then $D_\Sigma(\diverseSet)=\sum_\ell t_\ell\,(k-t_\ell)$~\cite{Malaguti2026_DiverseSolutions}.
This links \emph{MaxSum} to the frequency-based measures of Sections~\ref{sec:approx} and~\ref{sec:MGA}.
For the sake of completeness, we also introduce \emph{MinMaxDiff}:
\begin{itemize}
    \item $D_{\Delta}(\diverseSet) = \max_{x_i \in \diverseSet} \sum_{x_j \in \diverseSet : i \neq j} d(x_i,x_j) - \min_{x_i \in \diverseSet} \sum_{x_j \in \diverseSet : i \neq j} d(x_i,x_j)$ \\ (\emph{MinMaxDiff} / minimum sum difference/regret sum). 
\end{itemize}
Contrary to the other four objectives, for \emph{MinMaxDiff}, minimum difference/regret is the most diverse, i.e. this is not consistent with our standard \ac{DOP} formulation, which demands maximisation.

Parreño et al. find \emph{MaxSum} and \emph{MaxMinSum} to lead to similar solution structures, with little additional value in using the more complicated \emph{MaxMinSum} diversity measure. Both lead to points around the borders of the solution space, avoiding the central region, and both may select individually very close elements.
In comparison, the \emph{MaxMin}  model obtains representative points all over the space.
Parreño et al. also find \emph{MaxMin} to be easier to compute.
Empirically, they find \emph{MinMaxDiff} to be unsuitable for \ac{DO}, since it ignores the total distances between points, only considering equality thereof. 
For practical use, they recommend a bilevel approach where first the minimum distance is maximised and fixed, and then the total distance~\cite{Parreno2021}.

Any metric on $\mathcal{X}$ can serve as $d$. Most works use a norm-induced metric $d(x_i,x_j)=\lVert x_i-x_j\rVert$: the Hamming distance for binary problems (which equals the $\ell_1$-distance on $\{0,1\}^n$), or other $\ell_p$-norms. Few papers explicitly justify this choice; Glover et al. argue against both standard approaches, and instead propose using quadratic \emph{Mahalanobis} metrics, where $$d_S(x_i,x_j) = \sqrt{(x_i-x_j)^\intercal S (x_i-x_j)},$$ with $S$ being some symmetric positive-definite matrix~\cite{Glover2000}. 
Since $\lVert z\rVert_S=\sqrt{z^\intercal S z}$ is a norm, this metric is norm-induced as well.

Maximising diversity/dispersion is an established field of research, e.g. see Chandrasekaran \& Daughety for an early discussion of $p$-center and $n$-dispersion problems and the links between them~\cite{Chandrasekaran1981}.
Martí et al., who also contributed substantially to this literature, review developments since the 1980s~\cite{MARTI2022_review_DO}. They find that for all aforementioned problems/objectives effective (meta-)heuristics exist~\cite{Marti2023_book}.
For exact solutions, integer programming works well for \emph{MaxMin}, whereas \emph{MaxSum} instances can only be solved to optimality up to medium size~\cite{MARTI2022_review_DO}. There is also a publicly available set of benchmark instances\footnote{See the \href{https://grafo.etsii.urjc.es/optsicom/index.php.html}{Optsicom Project Website}.}. 
Martí et al. point to a research gap when it comes to computationally efficient exact approaches for medium to large instances, e.g. by exploiting polyhedral combinatorics for \ac{MILP}~\cite{MARTI2022_review_DO}.
On this, D'Ambrosio et al. proposed several \ac{MILP} formulations for selecting diverse solution sets~\cite{DAmbrosio2017}.
Recently, Lei et al. also proposed two exact algorithms for the maximum diversity problem, i.e. on a complete graph with non-negative edge weights, find a vertex set of cardinality $k$ such that the sum of all edge weights in the induced clique is maximised~\cite{Lei2026_MDP}.
In summary, provided a distance measure is specified, diversity selection problems can be solved in practice, if not always to optimality. However, note should be taken that the practical solvability and the structure of optimal solution sets may be highly dependent on the specific norm chosen.

Martí et al. also note that in recent years, constrained models have emerged to adapt classical diversity problems to real situations, e.g. by restricting the search to low-cost solutions. The authors argue that this constitutes a valuable research direction~\cite{MARTI2022_review_DO}.
For example, Rosenkrantz et al.\ study \emph{MaxMin} dispersion of facilities whose sites have capacities and costs. In their central problem, the minimum pairwise distance is maximised subject to a capacity requirement and a cost budget; they prove hardness results and give approximation algorithms, including approximation schemes for geometric versions~\cite{Rosenkrantz2000}.
Here, we find that many problem definitions blur the line between selecting and generating diverse solutions, which we focus on next.

\section{Generating Diverse Solution Sets}\label{sec:review_computation}
So far, we assumed the set of candidate solutions $\Xcand$ to be explicitly given. In most applications, we cannot assume that set to be given a priori. 
Instead, let $P$ again be the optimisation problem we are interested in. For simplicity, assume $P$ is bounded,  contains at least $k$ many feasible solutions, and is formulated as a minimisation problem.
Since $P$ is an optimisation problem, we are naturally interested in high-quality solutions.
There are two canonical approaches:

\begin{itemize}
    \item set a maximum objective value $c_{\max}$, and require $c(x) \le c_{\max}$ for all $x \in \diverseSet$
    \item set a maximum objective deviation $\alpha$\footnote{Alternatively, $\epsilon$ is frequently used. For the sake of readability, we use $\alpha$ throughout this manuscript.}, and require $c(x) \le (1+\alpha)\cdot c_{opt}, \alpha >0$
\end{itemize}

Interestingly, these two definitions are used in two mostly separated fields of research, i.e. graph theoretical research into \ac{DO} and \ac{MGA} in industrial engineering.
There is also a third strand of research that relates to \ac{EC}, which contains empirical and theoretical works.
For the rest of this manuscript, unless we specify otherwise, we understand \ac{DO} as finding a set of solutions of cardinality $k$ that maximises diversity, where each solution must have at most an objective of $c_{\max}$:

\begin{definition}[\acf{CDOP}\footnote{Malaguti et al.~\cite{Malaguti2026_DiverseSolutions} call this problem the \emph{Diversity Optimization Problem}; we reserve \ac{DOP} for selection from an explicit candidate set.}]
    Given
    \begin{itemize}
        \item a desired cardinality $k\in \mathbb{N}^{\ge2}$, 
        \item a set of feasible solutions $\mathcal{X} \subseteq \mathbb{R}^n\times \mathbb{Z}^m$, $\lvert \mathcal{X} \rvert \ge k$, \\ given implicitly by a formulation or oracle of size polynomial in $n + m$
        \item a set-level diversity functional $D: \mathcal{P}(\mathcal{X}) \to \mathbb{R}_{\ge0}$, 
        \item an objective function $c:\mathcal{X}\rightarrow\mathbb{R}$ and
        \item a desired objective bound $c_{\max}$.
    \end{itemize}
    Find
    \begin{itemize}
        \item a subset $\diverseSet \subseteq \mathcal{X}$ with cardinality $|\diverseSet| = k$  that maximises $D(\diverseSet)$
        \item with $c(x) \le c_{\max}$ for all $x \in \diverseSet$
    \end{itemize}
\end{definition}

This generalises the definition by Baste et al.~\cite{BasteEtAl2019DiverseHittingSets}, except that we require distinct solutions.
Absolute and relative bounds are interchangeable if $c_{opt}$ can be computed in polynomial time and $\alpha$ is part of the input: the relative variant reduces to the absolute one via $c_{\max}=(1+\alpha)\,c_{opt}$, or $\lfloor(1+\alpha)\,c_{opt}\rfloor$ for integer costs, and, for $c_{\max}\ge c_{opt}>0$, the absolute variant reduces to the relative one via $\alpha=c_{\max}/c_{opt}-1$. Polynomial-time algorithms and hardness results therefore carry over between the two variants.
If computing $c_{opt}$ is \NP-hard, this equivalence fails. 
Under an absolute bound, the feasibility of a candidate set can be checked in polynomial time, whereas deciding $c(x)\le(1+\alpha)\,c_{opt}$ can be \coNP-complete even if the base problem can be approximated to arbitrary precision: for the knapsack problem, for which a \ac{FPTAS} exists~\cite{Kellerer2004_Knapsack}, deciding whether a given solution is near-optimal is still \coNP-complete, see
Section~\ref{sec:results:Approx}.
Moreover, hardness results for $\alpha$ as part of the input do not imply hardness for a fixed $\alpha$. For instance, the \NP-hardness of diverse near-shortest paths uses a length bound of $|V|$, and whether the problem remains hard for bounds close to the shortest-path length is open~\cite{HanakaEtAl2022DiverseShortestPaths}.
Here, we specifically chose the absolute bound to avoid issues with negative objectives or optima close to zero, see  Definitions \ref{def:noss} and \ref{def:noss_trans_invariant}, and the respective part of the discussion.
This definition also mirrors what we observe in many practical applications: Stakeholders are interested in obtaining a reasonably sized set of meaningfully different high-quality options.

A structural difference between the definitions of the \ac{DOP} and the \ac{CDOP} lies in the fact that the former requires the near-optimal space to be explicitly given. 
To illustrate this, consider a digraph $G=(V,A)$ with $V=\{s=0,1,\dots,n-1,n=t\}$ and, for each $i\in\bar n$\footnote{For index sets, we use $\bar{n} = \{1, 2, ... , n\}$ throughout this work.}, $m$ parallel arcs $a_{i,j}$, $j\in\bar m$, from $i-1$ to $i$. If all arcs have identical cost, all $m^n$ $s$-$t$-paths are optimal.
Figure~\ref{fig:exponential} illustrates the graph:
\begin{figure}[H]
\Description{A path from s to t through nodes 1 to n-1, with three parallel arcs between each pair of consecutive nodes.}
    \centering
\begin{tikzpicture}[>=stealth, every node/.style={font=\small,draw,circle, minimum size=8mm, inner sep=2pt,}]
  \def\m{3}

  \node (s) at (0,0) {$s$};
  \node (a) at (2,0) {$1$};
  \node[draw=none] (b) at (4,0) {$...$};
  \node (c) at (6,0) {$n-1$};
  \node (t) at (8,0) {$t$};

  \foreach \u/\v in {s/a,a/b,b/c,c/t}
    \foreach \k in {1,...,\m} {
      \pgfmathsetmacro{\angle}{15*(2*\k-\m-1)}
      \draw[->] (\u) to[bend left=\angle] (\v);
    }
\end{tikzpicture}
    \caption{Trivial shortest $s$-$t$-path instance that has exponential optimal solution space if all arcs have the same cost.}
    \label{fig:exponential}
\end{figure}
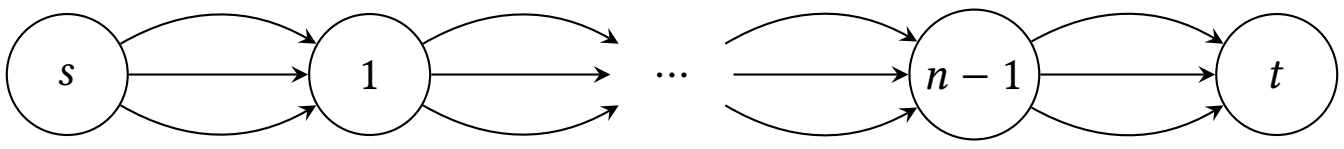

The explicit input of the \ac{DOP} lists all $m^n$ paths, whereas the graph encoding used by the \ac{CDOP} has only $nm$ arcs.
More generally, if the solution space of a problem is exponential, the same may apply for the near-optimal solution space.
Thus, explicitly computing the set of near-optimal solutions, i.e. $\{x\in\mathcal{X}:c(x) \le c_{\max}\}$, may not always be the best approach to solve a \ac{CDOP} variation.
Indeed, in Section~\ref{sec:polytimeCDOP} we see that, in some cases, polynomial time solvability of problems that have exponentially sized solution spaces, such as shortest paths, transfers to the corresponding \ac{CDOP}, depending on the choice of $D$, and on whether $c_{\max}=c_{opt}$.

Note that the \ac{DOP} and the \ac{CDOP} ask for a set of $k$ pairwise distinct solutions. Several works instead allow solutions to repeat, i.e.\ they optimise over $k$-tuples~\cite{BasteEtAl2019DiverseHittingSets,HanakaEtAl2021DiverseTreesPaths,HanakaEtAl2022DiverseShortestPaths}.
For \emph{MaxMin}, this makes no difference as long as at least $k$ distinct solutions satisfy $c(x)\le c_{\max}$, since any repetition yields $D_{\min}=0$.
For \emph{MaxSum}, it does: for candidates $\{0,1,2,3\}\subset\mathbb{R}$ with $d(x,y)=\lvert x-y\rvert$ and $k=4$, the only set of four distinct solutions has $D_\Sigma=10$, whereas the tuple $(0,0,3,3)$ attains $12$. With repetition allowed, a \emph{MaxSum} optimum may consist of $k/2$ copies of just two solutions~\cite{BasteEtAl2019DiverseHittingSets}.
Results for one variant therefore do not carry over to the other without an additional argument; Hanaka et al., for instance, obtain different approximation guarantees for the two~\cite{Hanaka_2023_ApproxDiverseSolutions}.
In Table~\ref{tab:diversity-results}, results for the variant with repetition are marked by~$^{\dagger}$.

Finally, we note that there are cases where \ac{CDOP} does not have a solution, but only a supremum. For a simple example, consider selecting $4$ maximally diverse points from the interval $[0,1]$, measured in terms of the total pairwise distance \emph{MaxSum}. Moving the smallest point to $0$ and the largest to $1$ never decreases \emph{MaxSum}, so any four distinct points
can be assumed to be $\{0,a,b,1\}$ with $0<a<b<1$, which gives $D_\Sigma=3+(b-a)<4$. The supremum $4$ is approached
for $a=\epsilon$, $b=1-\epsilon$ and $\epsilon\to0$, but is only attained by duplicate points.
Thus, it may be necessary to explicitly enforce a lower bound on the pairwise distance; formulation~\eqref{CDOP-MINLP} in Section~\ref{sec:SATandCP} illustrates this.

\subsection{\ac{SAT} and \ac{CP}}\label{sec:SATandCP}
Hebrard et al. systematically consider diversity (and similarity) in \ac{CP}. Our definition for \ac{CDOP} is a generalisation of their definition for MaxDiverse\emph{k}Set. To the best of our knowledge, they were the first to propose a formulation for \ac{DO} in constraint programming~\cite{Hebrard_2005_DiverseSolutions}.
To illustrate the principle behind this, let $\min c^{\intercal}x$ s.t. $Ax \le b, x \in \mathcal{X}$ be a \ac{MILP}, where we assume $Ax \le b$ to contain some constraint that restricts  solutions to at least a certain quality $c_{\max}$. 
Then, we solve the corresponding diversity problem for $k$ many solutions in a single step:

\begin{itemize}
    \item Introduce decision variables $x_i \in \mathcal{X}, i\in \bar{k}$ for each desired solution
    \item Introduce distance variables $y_{ij} \in \mathbb{R}_{\ge 0}, i,j \in \bar{k}, i < j$
    \item Solve the combined problem
        \begin{align*}
        &\max \sum_{i,j \in \bar{k}, i < j} y_{ij} & \tag{CDOP-MINLP} \label{CDOP-MINLP} \\
        & 
        Ax_i \le b, & \forall i \in \bar{k}\\
        &x_i \in \mathcal{X}, & \forall i \in \bar{k}\\
        &y_{ij} = d(x_i,x_j) & \forall i,j \in \bar{k}, i < j\\         &y_{ij} \ge \delta & \forall i,j \in \bar{k}, i < j
    \end{align*}
\end{itemize}

Here, $\delta>0$ enforces pairwise distinct solutions; for binary solutions and the Hamming distance, $\delta=1$. For solutions with continuous components, $\delta$ is a minimum separation chosen by the modeller, e.g. it could be the current machine precision. Without this constraint, the model solves the variant with repetition and/or it may become numerically unstable, depending on the choice of $d$.
The formulation above implies that as long as equality to the distance $d$ can be expressed through \ac{MILP} constraints, solving \ac{CDOP} is theoretically no harder than solving a general \ac{MILP}.
However, since the model contains $k$ copies of the original variables and $k(k-1)/2$ distance terms, the worst-case effort of a generic \ac{BNB} solver grows exponentially in $k$; whether the \ac{CDOP} itself is harder than its base problem depends on the problem, compare Section~\ref{sec:polytimeCDOP}.
Note that the choice of name, \ac{CDOP}-Mixed-Integer Non-Linear Programming (MINLP), is motivated by the fact that for general norms, the \ac{CDOP} is non-linear, even if the base problem is linear.

Introducing distance constraints, such as $y_{ij} = d(x_i,x_j)$, also introduces non-linearities, which can increase the theoretical and computational complexity of the problem~\cite{Holny2027}. 
Furthermore, the formulation given in \eqref{CDOP-MINLP} is highly symmetric, with identical subproblems that are only linked through the distance constraints. This can be a further challenge requiring symmetry breaking, or an opportunity if the symmetry can be exploited, with this being a textbook case for Dantzig–Wolfe/Lagrangian decomposition/reformulation~\cite{Desrosiers2026}. Malaguti et al.~\cite{Malaguti2026_DiverseSolutions} follow exactly this approach.
Hebrard et al. also propose a greedy algorithm, which Petit and Trapp generalise~\cite{Petit2015_constropt,PetitTrapp2019SolutionEngineering}. As a generic paradigm, they iteratively compute solutions that maximise the ratio of relative diversity to relative quality loss, as Trapp and Konrad do for \ac{BIP}, see Section~\ref{sec:MILP}.

The work by Hebrard et al. also links to the more recent discussions on stakeholder involvement~\cite{LOMBARDI_2025,Lomardi2025_withPfenninger}. In follow-up work, they consider global preference constraints, i.e. finding solutions that are at the same time similar to some and dissimilar to other solutions previously found~\cite{Hebrard2007}. Their motivation is interacting with stakeholders who cannot accurately formulate all solution requirements, but who can tell you "I like solutions A and B a lot, but not C".
For answer set programming, Eiter et al.~\cite{Eiter2013_ASP} study decision and optimisation versions of finding similar or diverse solutions, analyse their complexity, and compare an offline method, which computes all solutions and then selects similar or diverse ones, with three online methods that reformulate the program to compute the desired
solutions in a single run, compute them iteratively, or modify the solver's search.

Amongst other works in \ac{CP}, Ingmar et al. are notable for their systematic treatment of diversity objectives. They differentiate between pairwise diversity measures, and methods to aggregate those for a set of solutions. They propose a very general framework for diverse solutions for \ac{SAT}/\ac{BIP}~\cite{IngmarEtAl2020ModellingDiversity}. 
Agbaria et al. propose an application for diverse \ac{SAT} to hardware verification~\cite{Agbaria_2010_application}.
In follow-up work, Nadel works on the problem both theoretically and empirically. He finds modifying the search strategy of a standard heuristic to be effective at finding diverse solutions~\cite{Nadel2011DiverseSAT}.
Misra et al. study the (parametrised) complexity of finding two diverse \ac{SAT} solutions with respect to Hamming distances. They introduce \emph{Max/Exact Differ \ac{SAT}}, which ask whether two assignments differ in at least, or exactly, \(\delta\) variables, respectively. 
Both problems are polynomial-time solvable for hitting formulas and certain restricted affine and Krom formulas, but become \(\NP\)-hard and \(\mathrm{W[1]}\)-hard in other cases despite ordinary satisfiability remaining tractable. 
Notably, for affine formulas, \emph{Max Differ \ac{SAT}} is fixed-parameter tractable in \(\delta\) and admits a polynomial kernel, whereas \emph{Exact Differ \ac{SAT}} is \(\mathrm{W[1]}\)-hard~\cite{Misra2024}.

\subsection{Fixed-Parameter Tractability for \acp{CDOP}}\label{sec:FPT}
Unless stated otherwise, the results in this subsection concern solutions of bounded size, i.e.\ a \ac{CDOP} with cost $c(S)=|S|$ and $c_{\max}=N$, rather than optimal solutions only; the exception is the result on minimum $s$-$t$ cuts at the end. They show that under structural parameters such as solution size, treewidth or cliquewidth, diverse near-optimal solutions can be computed with moderate overhead.
Hanaka et al. showed that a broad class of diverse \acp{COP} is \ac{FPT}~\cite{HanakaEtAl2021DiverseTreesPaths}, complementing concurrent work by Fomin et al.~\cite{Fomin2020_ISAAC,Fomin2021_STACS}, which we discuss below.
Specifically, that includes all nowhere dense graphs for properties that can be expressed in terms of first-order logic.
Nowhere dense graphs include, e.g. planar graphs, graphs with excluded minors, and bounded degree graphs~\cite{NESETRIL2010,NESETRIL2011}.
Specifically, using a result by Grohe et al.~\cite{Grohe2017}, they find that:

\begin{theorem}[\cite{HanakaEtAl2021DiverseTreesPaths}]
Let \(G = (V,E)\) be a graph that is in a nowhere dense class of graphs.
Let \(\Pi\) be a property on graphs that is expressible by a formula \(\phi\) in first-order logic. Then, we can find \(k\) subgraphs \(H_1,\ldots,H_k\) of \(N\) vertices satisfying \(\Pi\) such that \(D_{\min}(V(H_1),\ldots,V(H_k))\) or \(D_\Sigma(V(H_1),\ldots,V(H_k))\) is maximised, in time \(f(|\phi|,N,k)|V|^{O(1)}\).
\end{theorem}

Fomin et al. isolate the role of the diversity measure~\cite{Fomin2021_STACS,FominEtAl2024DiverseCollectionsMatroidsGraphs}: if every pair of solutions must differ by at least a given (weighted) symmetric difference, i.e.\ under a \emph{MaxMin}-type criterion, finding diverse matroid bases and diverse common independent sets of two matroids is \NP-hard, and diverse perfect matchings remain hard already for two solutions, although each base problem is polynomial-time solvable. All three problems are \ac{FPT} when parametrised in the number of solutions and the required distance. By contrast, under \emph{MaxSum} and with repeated solutions allowed, diverse matroid bases can be computed in polynomial time~\cite{HanakaEtAl2021DiverseTreesPaths}, see Section~\ref{sec:polytimeCDOP}. For pairs of (maximum) matchings, see~\cite{Fomin2020_ISAAC,FominEtAl2024DiversePairsMatchings}.
Baste et al. further showed that Feedback Vertex Set and $d$-Hitting Set \acp{CDOP} are fixed-parameter tractable in solution size plus the number of solutions~\cite{BasteEtAl2019DiverseHittingSets}. 
They also showed how treewidth-based dynamic programming algorithms can be adapted to solve diverse problem variations in \ac{FPT} time, with the number $k$ of requested solutions being an additional parameter~\cite{BasteEtAl2022DiversityFPT}.
Drabik and Masařík extend this framework to cliquewidth, also covering certain dense graph classes. 
Using dynamic programming for a vertex problem on a cliquewidth decomposition, they show how to compute an optimally diverse collection with limited overhead. Consequently, the diverse variant of any monadic second-order logic (\(\mathrm{MSO}_1\))-expressible
vertex problem can be solved in linear \ac{FPT} time parametrised by the cliquewidth, the number \(k\) of requested solutions, and the number of quantifiers in the formula. Their framework additionally supports a broader class of diversity functions than the commonly studied \emph{MaxSum} and \emph{MaxMin} measures~\cite{Drabik2026}.
Dehaleesan et al. show that diverse minimum $s$-$t$ cuts are \ac{FPT} when parametrised in the number of cuts plus the minimum pairwise symmetric difference of any two cuts~\cite{Dehaleesan2026}.

\subsection{Polynomial-Time Solvable \acp{CDOP}}\label{sec:polytimeCDOP}
If our base problem is solvable in polynomial time, we would ideally like algorithms for the \ac{CDOP} to run in (comparable) polynomial time as well.
De Berg et al. identify general conditions for polytime solvability, and use those to obtain polynomial-time algorithms for finding diverse minimum $s$-$t$ cuts, diverse stable matchings, and diverse market-clearing price vectors.
They also present a simpler algorithmic framework for finding largest sets of pairwise disjoint solutions ~\cite{DeBergEtAl2025DiverseLatticeStructure,DeBergEtAl2023DiverseMinSTCuts}.
Iwamasa et al.\ model \ac{DO} as a network-flow problem~\cite{Iwamasa2025}. Their framework requires that (i) all solutions have the same cardinality and (ii) those solutions admit a lattice structure, and have a compact representation using the lattice. Then, computing $k$, not necessarily distinct, solutions that maximise the sum of pairwise Hamming distances, or the size of their union, reduces to a minimum-cost flow problem and, alternatively, to a maximum $s$-$t$ flow problem. 
They show that problems satisfying the structural conditions of De Berg et al.\ also satisfy theirs, so that for these two measures, the flow-based framework subsumes the lattice-based one. Combined with almost-linear-time minimum-cost flow algorithms~\cite{vandenBrand2023}, this yields, for instance, $O(n+(km)^{1+o(1)})$ time for $k$ \emph{MaxSum}-diverse minimum $s$-$t$ cuts in unweighted digraphs with $n$ vertices and $m$ arcs.
The choice of the diversity measure is decisive here. If, instead, every pair of minimum $s$-$t$ cuts must differ in at least $\delta$ edges (a \emph{MaxMin}-type threshold), the problem becomes \NP-complete already for $k=3$~\cite{DeBergEtAl2024DiverseMinSTCutsFull}; the best known algorithm is \ac{FPT} in $k+\delta$, see Section~\ref{sec:FPT}.
Hanaka et al.\ showed that $k$ spanning trees, and more generally $k$ bases of a matroid, maximising the sum of pairwise Hamming distances can be computed in polynomial time~\cite{HanakaEtAl2021DiverseTreesPaths}; this extends to weighted Hamming distances, arborescences and bipartite matchings of fixed size~\cite{HanakaEtAl2022DiverseShortestPaths}. These results concern arbitrary, not
minimum-weight, bases.

Amongst results on polynomial runtime, Hanaka et al. make an interesting observation: For the $k$-Diverse Shortest Path Problem, $k$ diverse shortest paths can be computed in $\mathcal{O}(k^2|E|^2 \log^2 |V|)$. However, they also show that finding diverse near-shortest paths with $c_{\max} > c_{opt}$ is \NP-hard~\cite{HanakaEtAl2022DiverseShortestPaths}.
That means it is possible that finding diverse optimal solutions is easy, but finding diverse near-optimal solutions is hard -- a counter-intuitive observation that might apply to other problems as well.
Gao et al. investigate near-optimal solutions for combinatorial dispersion problems, i.e. the \emph{MaxSum} measure over Hamming distances. 
They reduce the dispersion problem to budget-constrained optimisation, where one objective is optimised subject to a bound on another objective, and show that approximations can be transferred. This includes polytime approximation algorithms for diverse maximum matchings, shortest paths, global min-cuts, and minimum weight bases of a matroid, which again includes spanning trees. They also point to links to \ac{MOO}~\cite{Gao2022}.
G{\'a}lvez et al. also propose an approximation algorithm for what they call "diverse and nice triangulations", which means triangulations of a polygon that are within a certain factor of the optimum. For that, they link \ac{DO} to bi-criteria triangulations~\cite{Galvez2025}.
Gao et al. give bi-criteria guarantees: every returned solution is approximately optimal for the base objective, and the diversity of the returned set approximates the best diversity achievable under a (possibly stricter) quality requirement~\cite{Gao2022}. 
Gálvez et al. keep every triangulation within the quality bound and approximate the \emph{MaxSum} diversity within a factor of $1-\Theta(1/k)$~\cite{Galvez2025}.
Indyk et al.\ address a different question: they approximate the diversity of a subset selected from an explicitly given point set, using "composable core-sets"\footnote{For a point-set in a metric space, a core-set is a subset such that an approximate solution to the whole set can be obtained given the core-set alone. Composable sets preserve this property under set unions.} for diversity and coverage maximisation problems. 
They construct small core-sets with good approximation quality for a range of diversity maximisation problems. However, they also show that if a maximum-coverage-based objective is considered, small composable core-sets do not exist~\cite{Indyk2014}.  
In summary, making use of existing results in bi-criteria optimisation, via interpreting diversity as a solution/objective criterion, can be an effective strategy for designing approximation algorithms. Further, theoretical complexity may depend on the type of diversity measure,  as well as on whether optimal or near-optimal solutions are required.

\paragraph{Shortest Paths} Diverse shortest path problems have received significant attention in the literature.
As one of the earlier works on diversity optimisation, Johnson et al. consider routing along United States highways; they use a weighted sum of distance and travel time as edge weights, and suggest computing "different but nearly equal" routes via modifying the objective~\cite{Johnson1993}.
Their use-case is the routing of hazardous materials, where not having the materials routed through the same areas all the time represents a form of social equity.
They note that penalties can be applied to either edges/arcs or nodes, or both. Those penalties could be either additive or multiplicative, i.e. for an edge $e$, we either have $c'(e) = c(e) + \mathrm{const},\mathrm{const} > 0$ or $c'(e) = c(e) \cdot \mathrm{const}, \mathrm{const} > 1$, where the latter can apply to the current $c(e)$ or the original edge cost.

Akg\"un et al. review three existing approaches for generating dissimilar paths~\cite{akgun2000dissimilar}.
They note that $k$-shortest paths have --  by design -- a tendency to be spatially similar.
They then discuss three approaches for generating diverse shortest paths: First, \emph{Iterative generation}, where shortest paths are computed on objectives that are modified based on previously found paths.
Second, \emph{Gateway shortest paths}, which are based on a constrained shortest path problem originally proposed by Lombard and Church \cite{Lombard1993_Gateway}. Here, shortest paths are required to pass certain gateways, i.e. to go through different sequences of locations. 
More recently, Scaparra et al. extended this via first pre-computing shortest paths from every node in their grid~\cite{Scaparra2014}.
Third, \emph{Generate-and-select}: a large set of candidate paths is generated, e.g. by $k$-shortest-path enumeration~\cite{Yen1971_kSP,Lawler1972}, and a dissimilar subset is selected. 
Akg\"un et al. propose to perform this selection with a $p$-dispersion model that maximises the minimum dissimilarity (\emph{MaxMin}).
More recently, both formulations have been studied for road networks: Chondrogiannis et al.~\cite{Chondrogiannis2020} compute $k$ paths that are as short as possible subject to a bound on their pairwise similarity, whereas Häcker et al.~\cite{Haecker2021} maximise the diversity of $k$ paths subject to a length constraint, i.e.\ a \ac{CDOP} for shortest paths, and prove this problem \NP-hard.

\subsection{Diverse Solution Sets for \NP-hard \acp{CDOP}}\label{sec:approx}
For problems that are themselves \NP-hard, it is of interest how the hardness of these problems is affected if multiple diverse solutions are required, and which, if any, properties transfer from the base problem.
For the knapsack problem, Nikfarjam et al. proposed an algorithm based on \ac{QD}, which leads to a \ac{FPRAS} for the knapsack problem for suitable parameter settings~\cite{NikfarjamEtAl2022QDKnapsack}. The authors also do empirical experiments, showing that diverse knapsacks can be computed efficiently in practice.  
The latter also holds for a slightly different problem variant, where we denote by $$ h(i) := |\{x \in Q \mid x_i = 1\}|$$ the absolute frequency of item \(i\) in the population. 
Let $\lvert Q\rvert$ be the population size. Then $f(i) := \frac{h(i)}{\lvert Q\rvert}$ for $1 \leq i \leq n$ is the share of individuals in the population that contain item \(i\)~\cite{BossekEtAl2021DiverseKnapsack}. The aim is then to maximise the entropy measure $$H(Q) := - \sum_{i=1}^{n} f(i) \cdot \log f(i).$$

Both publications can be attributed to the field of \ac{EDO}. Note that historically, this entropy notion as well as several other diversity measures are actually based on information entropy, see Shannon's seminal work on entropy and information~\cite{Shannon1948}.

Nikfarjam et al.  proposed a heuristic to compute diverse, near-optimal \ac{TSP} tours, even if the optimal tour length is not known~\cite{Nikfarjam2021_TSP}.  Do et al. also confirm that for the \ac{TSP} the structure of diverse sets is highly dependent on the diversity measure chosen, both empirically and theoretically~\cite{Do2020}. 
De Berg et al.\ study diverse \ac{TSP} tours and Hamiltonian paths, where diversity means pairwise edge-disjointness, and introduce the \emph{price of diversity}~\cite{Berg2026_diversityTSP}. 
For a minimisation problem $\Pi$ with instance set $\mathcal{I}(\Pi)$, let $\mathcal{S}(I)$ be the family of $k$-sets of feasible solutions of instance $I$ that satisfy the diversity requirement, $\mathrm{cost}(S):=\max_{s\in S}c(s)$, and $\mathrm{OPT}(I)$ the optimal value of $I$. For the problem $\Pi_k$ of finding a cheapest such set, they define the price of diversity as 
$$\mathrm{PoD}(\Pi_k)=\sup_{I\in\mathcal{I}(\Pi)}\frac{\min_{S\in\mathcal{S}(I)}\mathrm{cost}(S)}{\mathrm{OPT}(I)}.$$
Unlike the ratio of Petit and Trapp~\cite{Petit2015_constropt}, which trades diversity against quality loss within one instance, the price of diversity measures the worst-case quality loss forced by a fixed diversity requirement.
Hanaka et al. also propose a general approximation framework based on enumerated top-$k$ weighted solutions with constant approximation factors. 
By applying their framework, they obtain efficient constant-factor approximation algorithms for finding diverse matchings and common bases of two matroids, and \acp{PTAS} for finding diverse solutions of minimum cuts and of interval scheduling~\cite{Hanaka_2023_ApproxDiverseSolutions}. 

\subsection{\acf{EDO} and \ac{QD}}\label{sec:Evolutionary}
Managing the diversity of a population is one of the building blocks of any evolutionary algorithm, as maintaining diversity in the population pool is needed to prevent premature convergence to a sub-optimal solution. 
To avoid premature convergence, so-called niching methods are used. In general, those rely on modifying the rules which govern which solutions are kept between iterations based on solution diversity, e.g. changing the fitness of a solution in a genetic algorithm based on the density of neighbours. We refer to Li et al. for a more detailed overview of this, as well as more recent research in the field \cite{Li2017_niching}. 
Notably, niching also fulfils an independent role, if generating multiple high-quality solutions is our aim.
Kruisselbrink et al. outline how niching can be used specifically to generate multiple diverse high-quality solutions in the context of multi-objective \ac{EC} for drug design~\cite{Kruisselbrink2009}.

As Neumann et al. showed, \ac{EDO} and evolutionary \ac{MOO} are linked, and diversity indicators used in the area of evolutionary \ac{MOO} can be used for \ac{EDO} as well~\cite{Neumann_2019_EDO_EMOO}.
Do et al.\ treat quality and diversity as two objectives and compute non-dominated trade-offs between them, instead of constraining one and optimising the other~\cite{Do2024_EMODO}.
An important framework in this context is \acf{QD}, i.e. \ac{EC} specifically concerned with finding large sets of high-quality, diverse solutions~\cite{Pugh2016_QDseminal}. There exists a designated website for the research community working on that\footnote{See \href{https://quality-diversity.github.io/}{https://quality-diversity.github.io/}.}.
This includes an overview of the literature, tutorials, and open-source implementations of several algorithms.
We outline the \emph{MAP-Elites} framework to illustrate how this is being used in \ac{EC}.
\emph{MAP-Elites} was initially proposed by Mouret and Clune \cite{Mouret2015}, and has since received widespread attention in the \ac{EC} community~\cite{QIN2026_QD_Survey}.
Broadly, it works as follows: First, a feature space of features of interest, e.g. share of night shifts per employee, is defined. Then, the feature space is discretised, for example in a grid based pattern. Then, an \ac{EC} algorithm is executed, where during each iteration the top candidate(s) per grid box are being kept, which then are subsequently used to generate the next generation of solution candidates.
This can be applied to optimisation under uncertainty with time constraints: the archive computed by \ac{QD} for a nominal problem can serve as a set of candidate solutions from which a solution that still performs well under adverse conditions can be selected~\cite{Chatzilygeroudis2021_QD_Review_So}, e.g.\ to switch to another production schedule if a machine is blocked.

\subsection{\acf{MILP} and \acp{NOSS}}\label{sec:MILP}
For \ac{BIP}, Trapp and Konrad propose that good solutions ought to maximise $$\frac{N(x)}{\Delta c(x)} = \frac{\text{relative solution diversity}}{\text{relative deterioration in objective function quality}}.$$

They then show that the diverse \ac{BIP} can be formulated as a hyperbolic \ac{BIP}~\cite{Trapp2015}, which they solve with Dinkelbach’s algorithm~\cite{Dinkelbach1967}. They validate computational performance on binary MIPLIB instances and multidimensional knapsack instances.
Specifically for $0$-$1$ \ac{MILP}, Glover et al. propose a "scatter search" algorithm that anticipates many concepts used in later works~\cite{Glover2000}. They iteratively generate solutions that maximise the minimum pairwise Hamming distance to the previously generated ones (\emph{MaxMin}), restricted to solutions with $c^\intercal x \le (1+\alpha)\, c^\intercal x^{**}$, $\alpha>0$, where $x^{**}$ is an optimal solution of the \ac{LP} relaxation. Then, they "connect" those solutions through paths constructed via directional rounding.

Greistorfer et al. consider whether it is better to generate multiple high-quality solutions at once or sequentially~\cite{GreistorferEtAl2008SequentialSimultaneous}. For knapsack problem variants, they  find sequential generation to be efficient in practice.
Notably, they motivate their work both with applications in \ac{EC}, and in \ac{MOO}. For the latter, they note that it is known in the field that the set of undominated solutions can be infinite for problems with continuous variables, so dissimilarity metrics are needed to reduce the number of undominated solutions.
Indeed, in the field of energy systems modelling, where \ac{DO} is reasonably common, sequentially generating diverse high-quality solutions via \ac{MILP} is the current state of the art. 
We cover these methods in more detail in the next section, but first formalise the understanding of near-optimality.

Established \ac{DO} approaches for \ac{MILP} draw on the notion of \acfp{NOSS}. That means that solutions are within a factor of $1+\alpha$ of the value of an optimal solution.
For energy systems modelling, a common application, this is sufficient, since the objective is generally cost, which tends to be non-negative. For general \ac{MILP}, however, we must differentiate between positive and negative objectives:

\begin{definition}[Near-optimal solution space]\label{def:noss}
Let $\mathcal{X}\neq\emptyset$ be the feasible set of a bounded optimisation problem with objective $c:\mathcal{X}\to\mathbb{R}$ and optimal value $C_{\min}:=\min_{x\in\mathcal{X}}c(x)$. 
For a slack parameter $\alpha\in[0,1]$, the \ac{NOSS} is $$ \mathcal{N}_\alpha := \{x\in\mathcal{X} : c(x)\le C_{\min}+\alpha\,\lvert C_{\min}\rvert\}. $$
Its elements are called \emph{near-optimal} solutions.
\end{definition}

For \ac{MILP}, we can ensure a solution is in $\mathcal{N}_\alpha$ by adding a corresponding constraint to the model; we refer to this as the \emph{cutoff constraint}.
Notably, \acp{NOSS} are not translation invariant, i.e. increasing all objective values by a fixed cost $M$ shifts the cutoff constraint by $M\alpha$. 
This can be problematic, if constant terms are part of the objective. 
For example, consider a multi-period investment problem where in each period only $\approx 10\%$ of the system is changed. For $\alpha = 0.1$, depending on how we model investment, the total slack is either $1\%$ or $10\%$ of the costs.
Also, if $C_{\min} = 0$, the definition above provides zero slack regardless of $\alpha$. 
To counteract this, we propose to define near-optimality relative to the range of the objective over the feasible set:

\begin{definition}[Relative near-optimal solution space]\label{def:noss_trans_invariant}
Let $\mathcal{X}$, $c$ and $C_{\min}$ be as in Definition~\ref{def:noss}, and let $C_{\max}:=\max_{x\in\mathcal{X}}c(x)$ be the worst feasible value. For $\alpha\in[0,1]$, the \emph{relative} \ac{NOSS} is $$ \mathcal{N}_\alpha := \{x\in\mathcal{X} : c(x)\le C_{\min}+\alpha\,(C_{\max}-C_{\min})\}.$$
\end{definition}

Similarly to Definition \ref{def:noss}, Definition \ref{def:noss_trans_invariant} also has some unwanted properties. 
It requires solving an additional optimisation problem and assumes that the inverse objective direction $-c$ is bounded over $\mathcal{X}$. Even if $C_{\max}$ is well-defined, it may be dominated by irrelevant extremes.
The results discussed below are largely independent of this modelling choice, provided that the near-optimal region is described by an additional linear constraint. However, it offers an alternative for cases where Definition \ref{def:noss} fails to effectively model near-optimality.

Recognising the relevance of having access to multiple near-optimal solutions, the paper \emph{Generating Multiple Solutions for Mixed Integer Programming Problems} by Danna et al. proposes the so-called \emph{one-tree} algorithm to automatically generate multiple near-optimal solutions during a single \ac{BNB} run.
Their algorithm works in two phases: In a first iteration, the optimal objective is determined via \ac{BNB}. While constructing the \ac{BNB} tree for that, nodes that might still contain new, different near-optimal solutions are not immediately pruned, but kept for later processing. 
In a second step, this modified tree is then searched for additional near-optimal solutions. The resulting algorithm performs well empirically~\cite{DannaEtAl2007GeneratingMultipleMIP}.
Danna and Woodruff also propose exact and heuristic approaches for the corresponding \ac{DOP}~\cite{DannaWoodruff2009DiverseMIP}.
A different approach to structured \ac{BNB} search is taken by Ahanor et al., who propose an algorithm called \emph{DiversiTree}, which, instead of partitioning the nodes, focuses on the branching node selection within the \ac{BNB} tree~\cite{AhanorMedalTrapp2024DiversiTree}.  
Malaguti et al.~\cite{Malaguti2026_DiverseSolutions} instead compute the whole pool at once: they maximise the total pairwise Hamming distance over the binary variables subject to a cutoff constraint, using a compact formulation and an exponential-size formulation solved by column generation, and report more diverse pools than the sequential and two-phase approaches of~\cite{Trapp2015,DannaWoodruff2009DiverseMIP}.
In summary, \emph{one-tree} modifies \ac{BNB} to retain near-optimal solutions, whereas \emph{DiversiTree} steers the search towards diverse ones.
Achterberg et al. consider the problem of enumerating all feasible solutions of an integer program; together with a cutoff constraint this enumerates the \ac{NOSS}. In general,  the solution space can be exponentially sized, and even counting its (near-optimal) elements is \sharpP-hard for some base problems in $\P$, see Section~\ref{sec:results:Approx}. Therefore, Achterberg et al. propose the concept of \emph{unrestricted subtrees}, i.e. \ac{BNB} nodes where all constraints are locally redundant, which they use to construct all solution vectors in a subtree~\cite{Achterberg2008}.
We note that this switches the emphasis of solution generation. Instead of visualising individual solutions, it is their features and their representation that are of interest.

\paragraph{Counterfactuals and Near-feasibility} To improve explainability of decision support, Kurtz et al.~\cite{Kurtz2026_CE} and subsequently Engelhardt et al.~\cite{Engelhardt2026_CE_Preprint} proposed transferring the concept of \acp{CE} from explainable artificial intelligence research to linear and integer optimisation, respectively.
A \ac{CE} is a (small) change in input parameters, i.e. $(c,A,b)$ for a standard \ac{MILP}, which leads to solutions having some desired property/being part of the space of solutions with a desired property, i.e. $\mathcal D$.
For practice, the authors recommend computing so-called relative \acp{CE}, which are points $(c,A,b)$ for which the intersection of the $\alpha$-near-optimal solution space $\mathcal{N}_\alpha$ and $\mathcal{D}$ is non-empty.
For a \ac{CE}, $\alpha$ can be negative as well. Since every point with $c(x)<C_{\min}$ is infeasible for the original data, a negative $\alpha$ is only meaningful when $(A,b)$ may change, i.e. when near-feasible solutions are admitted, e.g. a high-quality solution that violates a constraint by a small amount.
As such, a \ac{CE} extends the notion of the near-optimal to the near-feasible, e.g. in a crisis, a head nurse might temporarily be able to do assignments that violate work-time regulations in order to ensure sufficient staffing.
In machine learning, Mothilal et al. already ask for a diverse set of \acp{CE} and enforce diversity through a \ac{DPP}-based determinant term~\cite{Mothilal2020_DiCE}, which links \acp{CE} directly to Section~\ref{sec:DPP}.

\subsection{\acf{MGA}}\label{sec:MGA}
As noted before, there is a bundle of methods summarised under the term \ac{MGA} that are used to heuristically and iteratively compute potentially diverse solutions $\diverseSet$, mostly in industrial engineering. 
For that, normally modified weighted objective/sum methods are used; for a detailed comparison thereof we refer to the recent review by Lau et al.~\citep{Lau_2024}.

In general, generating different weighted objective vectors can be done in several ways: 
First, the original algorithm proposed when MGA was first developed is the \ac{HSJ} approach, which consists of minimising the (weighted) sum of those variables that were non-zero in any previous solutions~\cite{Brill1979, BrillChangHopkins1982MGA}.
DeCarolis and co-authors then transferred this to energy systems~\cite{DeCarolis2011MGAEnergyFutures,DeCarolisEtAl2016MGAEnergySystem}.
Clearly, this is closely related to the use of frequency-based diversity measures in \ac{EC}, see~\cite{BossekEtAl2021DiverseKnapsack}.
A variation thereof are distance-based measures, where each new vector maximises a distance to the (weighted) set of previous solutions
~\cite{Yeomans2019,PriceKeppo2017MGAUncertainty}. Here, the specific choice of distance measure matters, with Manhattan distances having the advantage of being easy to linearise for a fixed solution.
The random vector approach consists of randomly picking a subset of the variables of interest, setting their objective coefficients to $1$, and all other coefficients to $0$~\cite{Chang_1982}.
An extension thereof is the min-max approach, where variables can be assigned objective coefficients in $\{-1,0,1\}$, see~\cite{Lau_2024}. This can be de-randomised by explicitly enumerating all possible objective vectors.

An important property of interest in \ac{MGA} is whether, at least theoretically, the approach would be able to identify all vertices of the convex hull of the \ac{NOSS}, and whether we can avoid re-creating solutions. 
Note that \ac{MGA} explicitly includes the need for a \ac{DOP} in a second stage and/or at least a filtering of generated solutions. 
Pedersen et al. address this problem by proposing the \ac{MAA} framework~\cite{PEDERSEN_2021}. They exploit that for the \ac{LP} case, finding a diverse set of solutions can be interpreted as iterative convex-hull approximation, where the aim is to find a subset of points whose convex hull approximates the volume of the full solution space well.
For that, first find some initial solutions, then each face-normal vector of the resulting polyhedron either leads to a new solution, or shows that this face already lies on the boundary of the near-optimal space.
Schricker et al. extend this framework to discrete decisions, also considering the outer hull of the \ac{NOSS} polyhedron~\cite{SchrickerEtAl2025ModelingAllDiscreteAlternatives}.
Most recently, Turan et al. proposed the so-called \ac{ORACLE} framework for \ac{LP}-\ac{MGA}. Again using convexity arguments, they iteratively refine inner and outer approximations of the \ac{NOSS} polyhedron. The resulting \ac{ORACLE} algorithm converges to a desired tolerance level within a finite number of iterations~\cite{TuranMoretBardow2026Oracle}. In their work, Turan et al. also discuss concepts and  convergence for different alternative \ac{MGA} approaches, which we recommend for a more detailed overview of the topic~\cite{TuranMoretBardow2026Oracle}. 

On a different note, Turan et al. also propose comparing a near-optimal solution set with the outer approximation of the near-optimal region, asking “What is the most different design that another MGA method did not find?”~\cite{TuranMoretBardow2026Oracle}.
This can also serve as a blueprint for an evaluation criterion for comparing two sets of \ac{MGA} solutions. 
For that, let $\diverseSet_1,\diverseSet_2$ be two solution sets to either the \ac{DOP} or \ac{CDOP}. Then, we ask “For $\diverseSet_2$, what is the most different design that $\diverseSet_1$ did not find?”, which mathematically translates to 
$$\Delta_{2 \rightarrow 1} \coloneq \max_{x_i \in \diverseSet_2} \min_{x_j \in \diverseSet_1} d(x_i,x_j).$$

For faster \ac{LP}-based \ac{MGA}, Funke et al. and Lindner et al. propose simplex warm-starts, and report speed-ups when using those, compared to standard implementations~\cite{LindnerEtAl2024WarmStartingMGA,funke2024funplexmodifiedsimplexalgorithm}.

Finally, we would like to point towards how \ac{NOSS} and \ac{MGA} can be used to deal with uncertainty.
In this context, Grochowicz et al. consider a two-stage approach for renewable energy system design, where one of several weather years may realise. They propose individually computing the \ac{NOSS} for each scenario, and then intersecting the \acp{NOSS}. If that intersection is non-empty, it contains every solution minimising the maximum relative regret $\max_s (c_s(x)-c_s^*)/c_s^*$ (for $c_s^*>0$), i.e. designs that remain near-optimal in every weather year~\cite{Grochowicz2023}.
Notably, this approach also allows comparing the individual \ac{NOSS} of each scenario with their intersection, allowing analysis of how robust and non-robust solutions differ structurally.

\subsection{Result Diversification in Search Algorithms}\label{sec:search}
The concept of diversity and algorithmic exploitation thereof also applies to search results and recommender systems~\cite{Drosou2010_diverseSearchresults}. Here, Goldstein and Carbonell introduced the concept of maximal marginal relevance, where the choice of a next item in a list of search results depends on a weighted sum of its similarity to the search term, and its dissimilarity to previously found items~\cite{Goldstein1998_summarization}. Similarly, for generating diverse plans Sohrabi et al. recommend a two-stage approach: first compute the $k$-best plans, and then pick representatives~\cite{Sohrabi2016}.
For databases and search, Gollapudi and Sharma propose eight axioms, i.e. desirable properties for functions measuring the value of a (diverse) solution set. 
These include, amongst others, scale invariance with respect to input, monotonicity, as well as surjectivity,  for which they use the term richness. Furthermore, the evaluation ought to consider both diversity and solution quality. 
They also add the condition of "stability", which they interpret as meaning -- to stay with our notation -- if $\diverseSet_k$ is an optimal solution to a \ac{DO} problem with cardinality $k$, then there exists an optimal solution $\diverseSet_{k+1}$ for $k+1$ such that $\diverseSet_k \subseteq \diverseSet_{k+1}$~\cite{Gollapudi2009}.
Gollapudi and Sharma find no function can satisfy all their proposed axioms at the same time.
Alternatively, they consider a mono-objective formulation for the \ac{DOP}, i.e. given and finite $\Xcand$, in which the cost of each candidate is replaced by $$\bar{c}(x_i) \coloneq c(x_i) - \frac{\lambda}{\lvert \Xcand \rvert -1} \sum_{x_j \in \Xcand,\, j \neq i} d(x_i,x_j),$$ where $\lambda>0$ is a scaling parameter, and the $k$ candidates with the smallest $\bar{c}$ are selected~\cite{Gollapudi2009}. As $\bar{c}$ does not depend on the selected set, this formulation is solved exactly by sorting.

Borodin et al. focus on the \emph{MaxSum} case and extend this to monotone submodular functions. They show that for cardinality constraints a natural greedy algorithm (different from that of Gollapudi and Sharma) still achieves a 2-approximation.
For general matroid constraints, they propose a local search approach that provides a $2$-approximation, extending the classic Fisher, Nemhauser and Wolsey approximation result~\cite{Fisher1978_submodularityII} for submodular function maximisation subject to a matroid constraint. They also consider "dynamic updates", i.e. how well the current solution and its quality can be preserved if some values are perturbed~\cite{Borodin2012}.

\subsection{Determinantal Point Processes}\label{sec:DPP}
Another related field is that of \ac{DPP}, introduced by Macchi in the study of point processes exhibiting repulsion, motivated by fermionic systems~\cite{Macchi_1975}. On a finite ground set $\mathcal{X}$, an $L$-ensemble \ac{DPP} defines a probability distribution over subsets $Y\subseteq\mathcal{X}$ according to $$ \Pr(\mathbf{Y}=Y) = \frac{\det(L_Y)}{\det(I+L)},$$ where $L\succeq 0$ is a positive-semidefinite kernel and $L_Y$ denotes the principal submatrix of $L$ indexed by $Y$. The determinant assigns higher probability to subsets whose elements are collectively dissimilar according to the geometry induced by the kernel. 
In the commonly used factorisation $$ L_{ij}=q_i s_{ij}q_j, $$ the values $q_i\geq 0$ represent the individual quality of the elements, while the positive-semidefinite matrix $S=(s_{ij})$ represents their similarities. 
Consequently, $$ \det(L_Y)
= \left(\prod_{i\in Y}q_i^2\right)\det(S_Y).$$
If selected elements have very similar feature representations, the corresponding rows and columns of $S_Y$ become nearly linearly dependent and the determinant decreases. Thus, \ac{DPP} balance solution  quality and diversity through a determinant or volume criterion rather than through an aggregation of pairwise distances.
\ac{DPP} are connected to the \ac{DOP} in two distinct ways. First, sampling from a DPP produces random subsets biased towards diverse, high-quality elements. Conditioning on $|Y|=k$ gives a cardinality-constrained \ac{DPP}, commonly called a $k$-\ac{DPP}. Second, maximum a posteriori inference for such a model amounts to solving $$ \max \left\{ \det(L_Y):Y\subseteq\mathcal{X},|Y|=k \right\} ,$$ which can be interpreted as a determinant-based \ac{DOP}. 
For a positive-definite kernel $L$, this is the maximum-entropy sampling problem from experimental design, which Ko et al.\ show to be \NP-hard and solve exactly by \ac{BNB}, using an upper bound derived from eigenvalue interlacing~\cite{KoLeeQueyranne1995}.
Still, $\det(L_Y)$ is a global set functional rather than a metric, and the resulting notion of diversity depends on the chosen kernel. In machine learning, \ac{DPP} have been used for tasks such as selecting diverse and relevant search results and constructing non-redundant document summaries~\cite{Kulesza2012}.

\subsection{(Adaptable) Robust Optimisation}\label{sec:RO}
Intuitively, having access to a diverse set of good options should help protect against uncertainties. 
This idea is formalised in the concept of  $k$-adaptable \ac{RO}: Consider a two-stage \ac{RO} problem. The amount of possible changes to the solution after the realisation of uncertainty is a major driver of computational complexity. 
Thus, recourse is restricted to a finite number of contingency plans for the second stage.
The idea was initially proposed by  Bertsimas and Caramanis as an approximation for computationally challenging multi-stage optimisation, as well as a way to make \ac{RO} recourse more actionable, i.e. relevant to practice~\cite{BertsimasCaramanis2010FiniteAdaptability}. 
Notably, $k$-adaptability leads to approximation guarantees in the mathematical sense, depending on the specific structure of the uncertainty~\cite{BertsimasGoyalSun2011FiniteAdaptability}.
Hanasusanto et al. established the canonical two-stage \(k\)-adaptability model for binary recourse, analysed its approximation quality and complexity, and derived MILP reformulations~\cite{HanasusantoEtAl2015KAdaptability}. Subramanyam et al. later extend the framework to mixed continuous and discrete decisions in both stages, and propose a B\&B method with convergence guarantees~\cite{SubramanyamEtAl2020KAdaptability}.

Buchheim and Kurtz study the special case where there are no first-stage variables, i.e. the focus is no longer on finding one first-stage solution that enables good choices later on, but on finding a candidate set of solutions that performs well across all realisations of uncertainty.
They emphasise potential advantages of the approach using the example of recurring routing problems under uncertainty: Instead of recalculating a new optimal solution every day, it may be more practical to compute a good set of candidate solutions once, and then pick the best every day~\cite{BuchheimKurtz2017MinMaxMin}.

It is important to note that none of the authors above frame their work as \ac{DO}. Still, this is conceptually very close, because the properties of a good $k$-adaptable solution set would be to contain high-quality solutions that are meaningfully different -- which is in line with \ac{DOP}/\ac{CDOP}.

\section{Discussion}\label{sec:discussion}
First and foremost, we find that research on generating sets of diverse solutions is fragmented across several fields, with limited exchange in between. Table \ref{tab:diversity-results} summarises key research and discourses from each of them:

\begingroup
\scriptsize
\setlength{\tabcolsep}{3.5pt}
\renewcommand{\arraystretch}{1.08}

\begin{longtable}{p{2.1cm} p{2.75cm} p{2.75cm} p{3.25cm} p{1.75cm}}
\caption{Representative problems, diversity notions, and algorithmic results reviewed in Sections~\ref{sec:review_selection}--\ref{sec:review_computation}. ``Optimal only'' means $c_{\max}=c_{\mathrm{opt}}$; 
``near-optimal'' permits $c_{\max}>c_{\mathrm{opt}}$. 
$^{\dagger}$ solutions need not be distinct, see Section~\ref{sec:review_computation}.
The table is selective; the cited subsections contain qualifications and additional applications.}
\label{tab:diversity-results}\\
\hline
\textbf{Area} & \textbf{Setting / problem} & \textbf{Diversity criterion} & \textbf{Result / guarantee} & \textbf{References} \\
\hline
\endfirsthead

\multicolumn{5}{c}{\tablename~\thetable{} (continued)} \\
\hline
\textbf{Area} & \textbf{Setting / problem} & \textbf{Diversity criterion} & \textbf{Result / guarantee} & \textbf{References} \\
\hline
\endhead

\hline
\multicolumn{5}{r}{\textit{Continued on next page}} \\
\endfoot

\hline
\endlastfoot

\textit{Explicit candidate-set selection (\S\,\ref{sec:review_selection})}
& Classical dispersion / diversity selection
& \emph{MaxSum}, \emph{MeanSum}, \emph{MaxMin}, \emph{MaxMinSum}, \emph{MinMaxDiff}
& \NP-hard variants; effective metaheuristics and \ac{MILP} formulations
& \cite{Parreno2021,MARTI2022_review_DO} \\

& Facility dispersion with capacity or cost constraints
& Constrained \emph{MaxMin}
& Hardness results and algorithms for several constrained variants
& \cite{Rosenkrantz2000} \\

& Distributed point selection from explicit candidate set
& Space-filling, discrepancy, and orthogonality criteria
& Four \ac{MILP} formulations; the selection problems are \NP-hard
& \cite{DAmbrosio2017} \\
\hline

\textit{SAT and \ac{CP} (\S\,\ref{sec:SATandCP})}
& \emph{MaxDiverse}-$k$-Set; diverse or similar constraint satisfaction problem (CSP) solutions
& \emph{MaxSum} or \emph{MaxMin} over pairwise Hamming / variable-assignment distances
& Complexity classifications; global distance constraints, greedy methods, and \ac{CP} implementations
& \cite{Hebrard_2005_DiverseSolutions,Hebrard2007,Petit2015_constropt} \\

& General diverse-solution modelling for SAT / \ac{BIP}; diverse SAT search
& Pairwise measures and set aggregations; search-history-based diversity
& Declarative modelling framework; empirically effective modified SAT search heuristics
& \cite{IngmarEtAl2020ModellingDiversity,Nadel2011DiverseSAT} \\

& \emph{Max/Exact Differ \ac{SAT}} on affine, Krom, and hitting formulas
& Hamming distance between two assignments
& Polynomial-time cases; \NP-hardness, $\mathrm{W[1]}$-hardness, \ac{FPT}, and kernelisation results
& \cite{Misra2024} \\
\hline

\textit{Fixed-parameter tractability (\S\,\ref{sec:FPT})}
& Diverse first-order-definable subgraphs on nowhere-dense graph classes
& \emph{MaxMin} or \emph{MaxSum} Hamming distance on vertex sets
& \ac{FPT} parametrised by formula size, solution size, and number of solutions
& \cite{HanakaEtAl2021DiverseTreesPaths}$^{\dagger}$ \\

& Diverse $d$-hitting sets and feedback vertex sets 
& \emph{MaxSum} or \emph{MaxMin} pairwise Hamming distance
& \ac{FPT} parametrised by solution size and number of solutions
& \cite{BasteEtAl2019DiverseHittingSets}$^{\dagger}$ \\

& Vertex problems with treewidth- or cliquewidth-based dynamic programs 
& \emph{MaxSum}; broader diversity functions for cliquewidth
& Generic \ac{FPT} liftings; linear \ac{FPT} time for $\mathrm{MSO}_1$ under cliquewidth
& \cite{BasteEtAl2022DiversityFPT,Drabik2026} \\
& Minimum $s$-$t$ cuts in directed, edge-weighted graphs (optimal only)
& \emph{MaxMin} threshold: every pair of cuts differs in at least $\delta$ edges
& \NP-complete already for $k=3$; \ac{FPT} in $k+\delta$, $(k\delta)^{O(k^8\delta^8)}\,n^{O(1)}$ time
& \cite{Dehaleesan2026,DeBergEtAl2024DiverseMinSTCutsFull} \\
\hline

\textit{Polynomial-time and approximation results (\S\,\ref{sec:polytimeCDOP})}
& Minimum $s$-$t$ cuts; stable matchings; market-clearing prices (optimal only)
& \emph{MaxSum} Hamming and related lattice-compatible measures; disjointness
& Exact polynomial-time algorithms; strongly polynomial for minimum $s$-$t$ cuts
& \cite{DeBergEtAl2023DiverseMinSTCuts,DeBergEtAl2025DiverseLatticeStructure}$^{\dagger}$ \\
& Equal-size solution families representable by the ideals of a poset, incl. unweighted minimum $s$-$t$ cuts and
stable matchings (optimal only)
& \emph{MaxSum} Hamming; size of the union (coverage)
& Reduction to min-cost flow / max $s$-$t$ flow; e.g. $O(n+(km)^{1+o(1)})$ for \emph{MaxSum} $s$-$t$ cuts vs.\ $O(k^5n
^5)$ via submodular minimisation
& \cite{Iwamasa2025}$^{\dagger}$ \\

& Spanning trees and matroid bases (arbitrary, not minimum-weight)
& \emph{MaxSum} (weighted) Hamming distance
& Exact polynomial-time algorithms
& \cite{HanakaEtAl2021DiverseTreesPaths,HanakaEtAl2022DiverseShortestPaths}$^{\dagger}$ \\

& Diverse shortest $s$-$t$ paths (optimal only)
& \emph{MaxSum} weighted Hamming distance
& Exact polynomial-time algorithm; $O(k^2|E|^2\log^2|V|)$ for $k$ paths
& \cite{HanakaEtAl2022DiverseShortestPaths}$^{\dagger}$ \\

& Diverse short $s$-$t$ paths with $c_{\max}>c_{\mathrm{opt}}$ (near-optimal)
& \emph{MaxSum} weighted Hamming distance
& \NP-hard even for two paths with unit edge weights
& \cite{HanakaEtAl2022DiverseShortestPaths}$^{\dagger}$ \\

& Approximate shortest paths, matchings, minimum cuts, and minimum-weight matroid bases
& \emph{MaxSum} Hamming dispersion subject to a quality budget
& Bi-criteria / budget-constrained reductions give polynomial-time approximation algorithms
& \cite{Gao2022} \\

& Diverse triangulations; composable core-sets for diversity and coverage
& Problem-specific diversity / coverage criteria
& Approximation algorithms and compact core-sets; impossibility results when coverage is included
& \cite{Galvez2025,Indyk2014} \\
\hline

\textit{Hard \ac{CDOP}s and approximation (\S\,\ref{sec:approx})}
& Knapsack portfolios generated by \ac{QD} or \ac{EDO}
& Feature-map coverage or population entropy
& Expected pseudo-polynomial time; \ac{FPRAS} for knapsack quality
& \cite{NikfarjamEtAl2022QDKnapsack,BossekEtAl2021DiverseKnapsack} \\

& Diverse high-quality \ac{TSP} tours
& Edge-/variable-based distances; different entropy measures
& \ac{EC} heuristics; solution structure depends materially on the diversity measure
& \cite{Nikfarjam2021_TSP,Do2020} \\

& Two edge-disjoint tours / paths
& Price of diversity: worst-case quality loss caused by disjointness
& Almost-tight bounds for one-dimensional instances and general metric spaces
& \cite{Berg2026_diversityTSP} \\

& Diverse matchings, common matroid bases, minimum cuts, and interval schedules
& \emph{MaxSum} Hamming / symmetric-difference distance
& Constant-factor approximations for matchings and common bases; \acp{PTAS} for the latter two
& \cite{Hanaka_2023_ApproxDiverseSolutions} \\
\hline

\textit{\ac{EDO} and \ac{QD} (\S\,\ref{sec:Evolutionary})}
& Niching and evolutionary \ac{DO}, including multi-objective drug design
& Niching / crowding and multi-objective diversity indicators
& General heuristic frameworks; diversity indicators transfer from evolutionary multi-objective optimisation
& \cite{Li2017_niching,Kruisselbrink2009,Neumann_2019_EDO_EMOO} \\

& \ac{QD}; MAP-Elites as a grid/archive instantiation; stochastic post-evaluation
& Behavioural descriptors, archive coverage, and cell-wise quality
& Framework and algorithms; problem-specific runtime results rather than a general guarantee
& \cite{Mouret2015,Pugh2016_QDseminal,Chatzilygeroudis2021_QD_Review_So,QIN2026_QD_Survey} \\
\hline

\textit{\ac{MILP} and near-optimal solution spaces (\S\,\ref{sec:MILP})}
& Sequential diverse optima / near-optima for binary integer programs / $0$-$1$ \ac{MILP}
& Ratio of relative diversity to objective deterioration; \emph{MaxMin} variants
& Fractional programming via Dinkelbach's algorithm; computationally evaluated scatter-search and sequential heuristics
& \cite{Trapp2015,Glover2000,GreistorferEtAl2008SequentialSimultaneous} \\

& One-tree generation of multiple near-optimal \acs{MIP} solutions
& None during the search, \ac{DOP} needs to be solved afterwards
& Two-phase branch-and-bound; computational evidence, without a diversity-optimality guarantee
& \cite{DannaEtAl2007GeneratingMultipleMIP} \\

& Selecting a small diverse subset of \acs{MIP} solutions
& Pairwise-distance set objectives
& Exact and heuristic formulations for the explicit selection problem
& \cite{DannaWoodruff2009DiverseMIP} \\

& DiversiTree node selection within \ac{BNB}
& Diversity-aware node-selection score
& Heuristic with empirical diversity improvements; no optimality guarantee
& \cite{AhanorMedalTrapp2024DiversiTree} \\

& Counting / representing all feasible (with a cutoff: all near-optimal) integer solutions
& Unrestricted-subtree representation
& Exact compact counting / representation when unrestricted subtrees exist; output may be exponential
& \cite{Achterberg2008} \\
\hline

\textit{\ac{MGA} (\S\,\ref{sec:MGA})}
& Hop--Skip--Jump alternative generation
& Frequency penalty for variables used in earlier solutions
& Sequential heuristic; later transferred to energy-system models
& \cite{Brill1979,BrillChangHopkins1982MGA,DeCarolis2011MGAEnergyFutures,DeCarolisEtAl2016MGAEnergySystem} \\

& Distance-based, random-vector, and min--max \ac{MGA}
& Often Manhattan distance; random $\{0,1\}$ or min--max $\{-1,0,1\}$ objective coefficients
& Heuristic families; exhaustive coefficient enumeration derandomises the finite min--max variant
& \cite{PriceKeppo2017MGAUncertainty,Yeomans2019,Chang_1982,Lau_2024} \\

& Modelling All Alternatives for continuous and discrete models
& Inner-hull / facet coverage; outer-hull information in the discrete extension
& Convex-hull exploration for \ac{LP}; exploratory extension to discrete decisions
& \cite{PEDERSEN_2021,SchrickerEtAl2025ModelingAllDiscreteAlternatives} \\

& \ac{ORACLE} for convex near-optimal spaces
& Inner/outer approximation gap; directed set-distance criterion
& Finite convergence to prescribed tolerance under convexity assumptions
& \cite{TuranMoretBardow2026Oracle} \\

& Repeated \ac{LP} solves for near-optimal-space exploration
& Method-dependent
& Simplex warm starts yield substantial empirical speed-ups
& \cite{LindnerEtAl2024WarmStartingMGA,funke2024funplexmodifiedsimplexalgorithm} \\
\hline

\textit{Result diversification in search (\S\,\ref{sec:search})}
& Search-result diversification and diverse planning
& Maximal marginal relevance; quality--diversity combinations; $k$-best generation followed by representative selection
& Greedy / two-stage paradigms; no single set function satisfies all proposed diversification axioms
& \cite{Drosou2010_diverseSearchresults,Goldstein1998_summarization,Gollapudi2009,Sohrabi2016} \\

& Max-sum diversification with monotone submodular quality under a matroid constraint
& Weighted sum of submodular quality and metric dispersion
& Local-search 2-approximation
& \cite{Borodin2012} \\
\hline

\textit{\ac{DPP} (\S\,\ref{sec:DPP})}
& Finite \ac{DPP} and cardinality-constrained $k$-\ac{DPP}
& Determinant / volume criterion combining item quality and similarity
& Probabilistic subset sampling; fixed-cardinality maximum a posteriori is a determinant-based \ac{DOP}
& \cite{Macchi_1975,Kulesza2012} \\
\hline

\textit{$k$-adaptability in robust optimisation (\S\,\ref{sec:RO})}
& Two-/multistage robust optimisation; min--max--min robust \ac{CO}
& Worst-case value of the best among $k$ precomputed policies / solutions
& Approximation theory; \ac{MILP} reformulations; branch-and-bound with convergence guarantees
& \cite{BertsimasCaramanis2010FiniteAdaptability,BertsimasGoyalSun2011FiniteAdaptability,HanasusantoEtAl2015KAdaptability,SubramanyamEtAl2020KAdaptability,BuchheimKurtz2017MinMaxMin}
\end{longtable}
\endgroup

Across strands, the reviewed work shows two trends. First, guarantees are being added to methods that began as heuristics: \ac{MGA} started with heuristic alternative
generation~\cite{Brill1979,BrillChangHopkins1982MGA}, was adopted in energy-system planning~\cite{DeCarolis2011MGAEnergyFutures}, and has more recently been given convex-hull and convergence guarantees for the \ac{LP} case~\cite{TuranMoretBardow2026Oracle}; similarly, \ac{MILP} solution pools moved from two-phase generation and selection~\cite{DannaEtAl2007GeneratingMultipleMIP,DannaWoodruff2009DiverseMIP} to optimising the diversity of the whole pool~\cite{Malaguti2026_DiverseSolutions}. Second, theory has moved from optimal or size-bounded solutions~\cite{BasteEtAl2019DiverseHittingSets,HanakaEtAl2021DiverseTreesPaths} towards near-optimal
solutions and approximation~\cite{Gao2022,HanakaEtAl2022DiverseShortestPaths,Hanaka_2023_ApproxDiverseSolutions,Galvez2025}, and towards broader structural parameters and diversity
functions~\cite{Drabik2026}.
Next, we point out a number of areas where exchange between the different communities may lead to new insights.

\subsection{\ac{MGA} for \ac{MILP}}
\label{sec:results:MGA}
For the \ac{LP} case, only \ac{ORACLE} provides an explicit guarantee on the quality of approximation~\cite{TuranMoretBardow2026Oracle}. 
Notably, the group behind \ac{ORACLE} also provides an open source implementation via \emph{GitLab}\footnote{See \url{https://gitlab.ethz.ch/epse/systems-design-public/oracle-metric-and-method}.}. Together with the good computational performance (not benchmarked against \ac{MAA}), this makes this a good option for \ac{LP}-\ac{MGA}.

In comparison, only the modified \ac{MAA} approach by Schricker et al. was specifically designed for dealing with integer variables~\cite{SchrickerEtAl2025ModelingAllDiscreteAlternatives}.
While most other approaches generalise somewhat, repeatedly solving large, $\NP$-hard \ac{MILP} problems from scratch is computationally wasteful.
Instead, using the \emph{one-tree}~\cite{DannaEtAl2007GeneratingMultipleMIP} and the~\emph{DiversiTree}~\cite{AhanorMedalTrapp2024DiversiTree} algorithms may be a viable alternative for doing \ac{MGA} on \ac{MILP}.
Note that variations of algorithms for \ac{DO} in \ac{MILP} are already included in state-of-the-art \ac{MILP} solvers.
For example, \emph{Gurobi}'s \href{https://docs.gurobi.com/projects/optimizer/en/current/features/solutionpool.html}{SolutionPool} feature is meant to provide multiple solutions within a certain gap of the optimum. \emph{SCIP} contains an \href{https://www.scipopt.org/doc/html/REOPT.php}{implementation of a reoptimisation algorithm} proposed by Gamrath et al., which uses the same idea as in \emph{one-tree}, but combines it with a check for similarity in the modified objective. This increases the chance of the solver being able to re-use information during a warm-start, which improves runtime~\cite{Gamrath_2015}.
\emph{Gurobi}'s multi-scenario feature also supports the reoptimisation of similar scenarios.
Notably, \emph{CPLEX} offers a \href{https://www.ibm.com/docs/en/SSSA5P_22.1.1/ilog.odms.cplex.help/CPLEX/Parameters/topics/SolnPoolReplace.html}{solution pool replacement strategy} that can replace solutions so as to build a diverse pool, and a \href{https://www.ibm.com/docs/en/SSSA5P_22.1.1/ilog.odms.cplex.help/refcallablelibrary/mipapi/populate.html}{\emph{populate} procedure} that first solves the problem and then generates further solutions by continuing to explore the stored search tree, which mirrors the two phases of the \emph{one-tree} algorithm~\cite{DannaEtAl2007GeneratingMultipleMIP}.
Thus, for using approaches like min-max and random vector \ac{MGA}, we recommend first partitioning objective vectors into similar groups, and then solving the group clusters as sequential warm-starts, ideally making use of existing solver features.
The \emph{one-tree} algorithm~\cite{DannaEtAl2007GeneratingMultipleMIP} only generates a pool of near-optimal solutions; diversity enters through a subsequent selection
step~\cite{DannaWoodruff2009DiverseMIP}, i.e. via solving a \ac{DOP}. 
How well this two-phase approach performs for \emph{MaxMin}- or coverage-type measures is, to our knowledge, open.
More generally, there is currently neither a systematic comparison of designated \ac{MGA} algorithms for the integer case and either \emph{one-tree} or \emph{DiversiTree}, nor of how well default solver features perform compared to designated \ac{MGA} algorithms for the \ac{MILP} or \ac{LP} case.

Furthermore, the use of Manhattan/$\ell_1$ norms, i.e. the sum of the absolute values of element-wise differences of two vectors, weights a sum of small deviations the same as a single large deviation, e.g. $\lVert (1, ...\, ,1)^\intercal - (2, ...\,, 2)^\intercal \rVert_1\, = n = \lVert (1, ...\,, 1,1)^\intercal - (1, ...\,,1, 1+ n)^\intercal \rVert_1$ for vectors of length $n$. For comparison, under the Euclidean norm we have $\lVert (1, ...\, ,1)^\intercal - (2, ...\,, 2)^\intercal \rVert_2\, = \sqrt n < n = \lVert (1, ...\,, 1,1)^\intercal - (1, ...\,,1, 1+ n)^\intercal \rVert_2$ for $n \ge 2$. However, many stakeholders might consider $(1, ...\,,1, 1+ n)$ to be more meaningfully different from $(1, ...\,,1)$ than $(2, ...\,,2)$.
Given that many solvers can also handle quadratic objectives, there is particular value in investigating how to model distance constraints in a computationally efficient manner, see the work by Hojny and Liberti~\cite{Holny2027}, which we discuss in the context of Subsection~\ref{sec:results:Covering}.

From a point of view of decision support, in many applications, discovering and correctly modelling stakeholder preferences can be a major challenge.
\ac{MGA} can be used to learn stakeholder preferences~\cite{Lomardi2025_withPfenninger}. 
For that, Lombardi and Pfenninger propose designing a system iteratively: First, a  tentative MGA design space is considered, and then evaluated together with stakeholders. Iterative updating of the near-optimal space then allows both preference discovery and stakeholder engagement.
In that sense, considering near-optimal solutions is also linked to acknowledging ubiquitous model errors -- a stakeholder preferring a sub-optimal solution is not acting irrationally, but instead using their domain expertise to consider issues that are outside the scope of our model.
The question ``What are the features of good solutions?'' from Section~\ref{sec:intro} is closely linked to ``Why is a certain solution optimal (and others not)?''.
Machine learning has an exact analogue: the \emph{Rashomon set} of a learning problem contains all models whose empirical loss lies within an additive slack $\theta$ of the best one, i.e.\ it is a \ac{NOSS} in model space, and its relative volume, the \emph{Rashomon ratio}, is used to argue that simpler, interpretable models of near-optimal accuracy exist~\cite{Semenova2022_Rashomon}; this mirrors the volume-based view of the \ac{NOSS} in Section~\ref{sec:results:Approx}.
In a similar vein, counterfactual explanations ask for solutions with certain features~\cite{Kurtz2026_CE,Engelhardt2026_CE_Preprint}. 
For all of the cases above, the development of more efficient computational methods is of interest to practice.

\subsection{Approximation}
\label{sec:results:Approx}
For the explicit-set problem, constant-factor approximation algorithms have been established for both \emph{MaxMin} and \emph{MaxSum} dispersion in metric spaces~\cite{Ravi1994_Dispersion,Hassin1997_Dispersion}. Thus, we  focus on the \ac{CDOP}.

In the bounded \ac{LP} setting, the \ac{NOSS} is a convex polytope. This leads to several approximation problems: volume estimation, uniform sampling, and constructing a finite set of solutions whose convex hull or neighbourhoods represent the \ac{NOSS}. Randomised polynomial-time volume approximation for convex bodies was established by Dyer, Frieze, and Kannan~\cite{Dyer1991}, while more recent software provides practical volume-estimation and sampling methods for explicitly represented polytopes~\cite{Chalkis2021}. These problems must be distinguished from the inner-approximation problem addressed by \ac{MAA}~\cite{PEDERSEN_2021}, which seeks solutions whose convex hull approximates the \ac{NOSS}. 
The most recent \ac{ORACLE} approach for \ac{MGA} is closest to the above-mentioned research: it bounds the \ac{NOSS} between an inner and an outer approximation, and measures their maximum distance, since volume-based measures are tractable only in low dimensions~\cite{TuranMoretBardow2026Oracle}.
Apart from that, there appears to be little exchange between \ac{MGA} and existing approximation results, see e.g.~\cite{Gao2022,Indyk2014}. 
Given that for most practical applications, having an optimal solution is optional, and only having a reasonably priced solution is required, solving the \ac{CDOP}  approximately is a research gap that is still open for many problems. 

\paragraph{Approximability and \acp{NOSS}}
A $(1+\alpha)$-approximation algorithm finds \emph{one} element of $\mathcal{N}_\alpha$. Its existence does not imply that membership in $\mathcal{N}_\alpha$ can be decided, or that its elements can be counted or sampled, in polynomial time. We discuss these cases, and enumeration, briefly:

\emph{Membership.} Consider a knapsack problem $\max\{c^\intercal x : w^\intercal x\le B,\,x\in\{0,1\}^n\}$ with positive integer weights and optimal value $c^\intercal x^*>0$. Let $\mathcal{N}_\alpha=\{x : c^\intercal x\ge(1-\alpha)c^\intercal x^*, x \in \mathcal{X}\}$ be the maximisation version of Definition~\ref{def:noss}. 
For any fixed rational slack $\alpha\in[0,1)$, deciding whether $x$ is part of $\mathcal{N}_\alpha$ is \coNP-complete, although knapsack admits an \ac{FPTAS}~\cite{Kellerer2004_Knapsack}. This is because to prove that $x$ is not in $\mathcal{N}_\alpha$, it suffices to provide a single solution $x'$ with $c^\intercal x<(1-\alpha)c^\intercal x'$. However, proving that $x$ is near-optimal requires us to show that $c^\intercal x\ge(1-\alpha)c^\intercal x'$ for all feasible solutions $x'$, i.e.\ to certify an upper bound on the optimal value, for which no short certificate exists unless $\NP=\coNP$. Hardness follows by a reduction from the \NP-complete knapsack decision problem~\cite{Karp1972}: for $\alpha=a/b$ and an integer $T$, multiply all profits by $b$ and add an item of weight $B$ and profit $(b-a)T$; this item fits only on its own, and the solution consisting of it alone lies in $\mathcal{N}_\alpha$ if and only if the original optimum is at most $T$.

\emph{Counting and sampling.} Even if base problems are solvable in polynomial time, counting near-optimal solutions may be hard: 
Valiant showed that computing the permanent of a \{0,1\}-matrix is \#\P-complete~\cite{Valiant1979}.
This applies, for example, to minimum-cost perfect matching in a bipartite graph with unit costs: every perfect matching is optimal, so $\mathcal{N}_0$ is the set of all perfect matchings, whose number is the permanent of the biadjacency matrix~\cite{Valiant1979}.
Under an absolute bound $\tau$, deciding whether $\{x : w^\intercal x\le B,\ c^\intercal x\ge\tau\}$ is non-empty is the knapsack decision problem, so no \ac{FPRAS} for its cardinality exists unless $\NP=\RP$, whereas determining the number of feasible knapsack solutions admits a deterministic \ac{FPTAS}~\cite{Gopalan2011,Gawrychowski2018}. While this also holds for the number of solutions of a constant number of knapsack constraints $w^{(j)\intercal}x\le B_j$~\cite{Gopalan2011}, the objective cut $c^\intercal x\ge\tau$ is a covering constraint and not of this form. Since almost-uniform sampling and approximate counting are polynomially equivalent for self-reducible problems~\cite{Jerrum1986}, the same limitation applies to sampling-based exploration of discrete \acp{NOSS}, in contrast to the polytope case above.

\emph{Enumeration.} Since $\mathcal{N}_\alpha$ can be exponentially large, enumeration algorithms are judged by the time between consecutive outputs rather than by their total running time. If the base problem with some variables fixed can be solved in time $t(n)$, Lawler's procedure computes the $K$ best solutions in $O(K\,n\,t(n))$ time~\cite{Lawler1972}, and thus enumerates $\mathcal{N}_\alpha$ in order of cost. For harder problems, Kobayashi et al.\ call an enumeration algorithm approximate if it outputs all solutions of weight at most $\tau$ and possibly further solutions of weight at most $\gamma\tau$. They then propose algorithms with constant $\gamma$ for minimal vertex covers, minimal dominating sets in bounded-degree graphs, minimal feedback vertex sets and minimal hitting sets in bounded-rank hypergraphs~\cite{Kobayashi2025_ApproxEnum}.

On a more fundamental level, all polynomial cases of \ac{DO} problems we saw, e.g. shortest paths, matroid bases and minimum $s$-$t$ cuts, have some structural properties that allow for optimisation in polynomial time. 
Near-optimal sets may lose that structure, as we saw in the result by Hanaka et al. that diverse shortest paths are solvable in polytime, but diverse near-shortest paths are \NP-hard~\cite{HanakaEtAl2022DiverseShortestPaths}.
Parametrised complexity offers a counterpoint: the \ac{FPT} results of Section~\ref{sec:FPT} are stated for
size-bounded rather than optimal solutions, so near-optimality alone does not destroy tractability once a structural
parameter is bounded.
Then, what determines which properties transfer and which do not? Or, more specifically: For which base problems does moving from \(c_{\max}=c_{\mathrm{opt}}\) to \(c_{\max}>c_{\mathrm{opt}}\) change complexity, and how does this depend on the choice of \emph{MaxSum}, \emph{MaxMin}, or coverage?

\subsection{Coverage as a Diversity Measure}
\label{sec:results:Covering}
Existing diverse-solution methods mostly optimise separation among returned solutions, whereas decision support often needs coverage of the near-optimal space. For MILPs, this distinction is underdeveloped theoretically and practically.

However, we saw two examples of similar approaches used in different fields: First, the notion of quality diversity in \ac{EC}~\cite{Pugh2016_QDseminal}, and second, the \emph{inter-diversity} constraints introduced by Ingmar et al.~\cite{IngmarEtAl2020ModellingDiversity}.

We note another conceptual link to \emph{local branching} for \ac{BIP}, as introduced by Fischetti and Lodi~\cite{FischettiLodi2003LocalBranching}. For any feasible reference solution $\bar{x}$, they define its support as $S = \{j \in \bar{n}~\lvert~\bar{x}_j = 1\}$. Then, the $r$-OPT neighbourhood for the solution can be described as
$$\Delta (x,\bar{x}) = \sum_{j\,\in\,S} (1-x_j) + \sum_{j\,\in\,\bar{n}\setminus S} x_j \le r$$
Furthermore, they note that this allows branching on 
$$\Delta (x,\bar{x}) \le r~\mathrm{(left~branch)}~\mathrm{or}~\Delta (x,\bar{x}) \ge r + 1~\mathrm{(right~branch)}.$$
Now assume we are only interested in solutions that differ at least by a value of $r+1$ and we already found some solutions. Then, for all further searches we can explicitly exclude the left branches. By doing so, we can iteratively construct a cover of our \ac{NOSS}, where at the end, any near-optimal solution differs by at most $r$ from one of our cover solutions.
Formally, this is the covering counterpart of the $k$-center problem~\cite{Gonzalez1985}:

\begin{definition}[Solution Cover]\label{def_cover}
Let $d$ be a metric on $\mathcal{X}$, $Y\subseteq\mathcal{X}$ the set to be covered (e.g.\
$Y=\mathcal{N}_\alpha$) and $r\ge0$. A finite set $\diverseSet\subseteq Y$ is an
\emph{$r$-cover of $Y$} if for every $y\in Y$ there is $x\in\diverseSet$ with $d(x,y)\le r$.
It is \emph{minimal} if no proper subset of $\diverseSet$ is an $r$-cover of $Y$, and
\emph{minimum} if no $r$-cover of $Y$ has fewer elements.
\end{definition}

One advantage of the cover approach is that we can adjust the resolution $r$ to approximate the optimal objective value arbitrarily well, provided the objective is linear. Proposition~\ref{thm:cover_apx} illustrates how the approximation guarantee immediately follows from linearity/Lipschitz continuity. 
This is a standard property of covers; for the sake of completeness, we provide a proof in Appendix~\ref{app:proof_cover}.

\begin{proposition}[Approximation Quality of Solution Covers]
\label{thm:cover_apx}    
Let $\mathcal{X}\subseteq\mathbb{R}^n\times\mathbb{Z}^m$ be the bounded feasible set of $\min\{c^\intercal x : x\in\mathcal{X}\}$ with $c\in\mathbb{R}^{n+m}$, and let $x^*\in\mathcal{X}$ be an optimal solution. Let $\lVert\cdot\rVert$ be a norm on $\mathbb{R}^{n+m}$, $d(x,y)=\lVert x-y\rVert$, and $C_d:=\lVert c\rVert_*=\max_{\lVert z\rVert\le 1}c^\intercal z$ the dual norm of $c$. 
Then, every $r$-cover $\diverseSet$ of a set $Y\subseteq\mathcal{X}$ with $x^*\in Y$, e.g. $Y=\mathcal{N}_\alpha$, contains some $x_c\in\diverseSet$ with
$$ 0\le c^\intercal x_c-c^\intercal x^*\le C_d\, r. $$
\end{proposition}

For the $\ell_1$-norm, and hence for the Hamming distance on binary problems, $C_d=\lVert c\rVert_\infty=\max_i\lvert c_i\rvert$; for the Euclidean norm $C_d=\lVert c\rVert_2$, and for a Mahalanobis norm $\lVert\cdot\rVert_S$ we get $C_d=\sqrt{c^\intercal S^{-1}c}$.
In particular, the bound applies to covers of $\mathcal{N}_\alpha$, as produced by the
procedure above. 
Since elements of $\mathcal{N}_\alpha$ already satisfy $c^\intercal x\le c^\intercal x^*+\alpha\,\lvert c^\intercal x^*\rvert$, the bound is informative only if $C_d\,r<\alpha\,\lvert c^\intercal x^*\rvert$. It is an absolute bound, so the relative error may be
large if $c^\intercal x^*$ is close to zero.

The notion of covers is not new; standard research questions include: given a quality-bounded feasible set, what is the smallest \(r\)-cover, or the smallest achievable radius with \(k\) representatives? 
Of specific interest might also be which approximation or \ac{FPT} guarantees transfer from established theory on \(k\)-center, covering, dispersion, or core-sets?

For the non-linear distance constraints that covers require, Hojny and Liberti recently  proposed more efficient methods of handling Euclidean distance constraints~\cite{Holny2027}, building on earlier work by Locatelli and Raber~\cite{Locatelli2002}.
These methods will be implemented in the open-source \emph{SCIP} solver as a default feature in version 11\footnote{See the corresponding blog post: \href{https://scipopt.org/blog/index.php?post=2026-09-25-prop-distance}{https://scipopt.org/blog/index.php?post=2026-09-25-prop-distance}.}.
One interesting question to direct further research in this context would be what distance measures, beyond the Euclidean norm, real-world decision makers prefer to use. How would those decision makers evaluate the difference between portfolios, vehicle routes or staff schedules?

\subsection{Algorithmic Uses of Solution Diversity}
\label{sec:results:Algorithms}

\paragraph{Stochastic and Robust Optimisation}
As we saw before, \ac{DO} can be used to compute solutions to scenario-based robust optimisation problems by intersecting \acp{NOSS}~\cite{Grochowicz2023}; the resulting solutions are near-optimal in every scenario.
It would be of interest to evaluate under what conditions similar approaches lead to approximate or even provably optimal solutions for robust or stochastic optimisation problems, and to what extent this depends on the specific choice of metrics, problems and uncertainty sets.

For example, consider a \ac{RCO} \emph{MinMax} problem under discrete uncertainty~\cite{GoerigkHartisch2024}, i.e. we have different potential objective vectors $\mathcal{U} = \{c^1, ... ,c^M\} \subseteq \mathbb{R}^n$, and a feasible region $\mathcal{X} \subseteq \{0,1\}^n$. Then, the \ac{RCO} problem is
$$\min_{x \in \mathcal{X}} \max_{c \in \mathcal{U}} \sum_{i \in \bar{n}}c_ix_i.$$

Notably, $F(x)=\max_{c\in\mathcal{U}}c^\intercal x$ is the support function of $\mathcal{U}$, evaluated at $x$. For any norm $\lVert\cdot\rVert$ on $\mathbb{R}^n$ it is Lipschitz continuous with constant $L=\max_{c\in\mathcal{U}}\lVert c\rVert_*$, since
$$ \lvert F(x)-F(y)\rvert\le\max_{c\in\mathcal{U}}\lvert c^\intercal(x-y)\rvert\le\max_{c\in\mathcal{U}}\lVert c\rVert_*\,\lVert x-y\rVert. $$
For the Hamming distance on binary $x$, this gives $L=\max_{c\in\mathcal{U}}\lVert c\rVert_\infty$.

Thus, we can apply the standard Lipschitz continuity argument from Proposition \ref{thm:cover_apx}\footnote{Notably, the Lipschitz continuity is not restricted to the admittedly simple discrete \emph{MinMax} problem, see Chan and Mar for a more involved discussion of Lipschitz continuity in \ac{RO}~\cite{Chan2017}.} for covers and provide an a priori approximation guarantee. 
The robust optimum $x_R$ is unknown, but any feasible $\hat x$ gives $c^\intercal x_R\le
F(x_R)\le F(\hat x)$ for all $c\in\mathcal{U}$. Hence $x_R\in Y:=\{x\in\mathcal{X}:
c^\intercal x\le F(\hat x)\ \forall c\in\mathcal{U}\}$, and the argument of
Proposition~\ref{thm:cover_apx}, applied to $F$, shows that every $r$-cover of $Y$ contains
some $x_c$ with $F(x_c)-F(x_R)\le L\cdot r$.
Similarly, one might consider iteratively refining $r$ or performing an exact search not over the whole cover, but only in promising regions thereof.

The concept underlying the attempt to solve \ac{RO} problems with \ac{MGA} is that if we have a property that is hard to optimise against, but easy to evaluate, e.g. the robust cost across a set of scenarios, it may be beneficial to disregard this first. We can then compute a number of candidate solutions, and select a best suited one with respect to our property of interest. 
The "compute alternatives, check property on alternatives" principle is well-established, e.g. consider Johnson et al.'s 1993 suggestion to first compute alternatives, and then to check a posteriori the population density along a near-shortest path -- avoiding a bi-objective constrained shortest path problem~\cite{Johnson1993}.

\paragraph{Interdiction} There is also a strong link to interdiction problems.
Assume we have a combinatorial minimisation problem $P = \min \{\sum_{i \in \bar{n}} c_ix_i:  x\in \mathcal{X} \subseteq \{0,1\}^n, c_i \in \mathbb{R}\}$. 
Now, we consider the $k$-interdiction version thereof, a two-player game: The first player can select up to $k$ indices $i \in \bar{n}$, for which $c_i$ is increased by some fixed value $\hat{c}_i$. The second player then solves the modified problem, i.e. we get 
$$\underbrace{\max_{I \subseteq \bar{n},\lvert I \rvert \le k}}_{\mathrm{Interdiction}} \underbrace{\min_{x\in \mathcal{X}} \sum_{i \in \bar{n}} c_ix_i}_{\mathrm{Original~problem}} + \underbrace{\sum_{i \in I} \hat{c}_ix_i}_{\mathrm{Interdiction~costs}}.$$
Here, the effect of increasing $k$, i.e. interdicting elements, scales with the availability of diverse near-optimal solutions, as illustrated through the objective bounds given in Proposition~\ref{thm:interdiction_bound}. The model used is the shortest-path interdiction model of Israeli and Wood~\cite{Israeli2002} with general binary follower problems; as in their covering decomposition, restricting
the follower to a subset of solutions yields an upper bound:

\begin{proposition}[Disjoint Solution Set Bounds for Interdiction Problems]\label{thm:interdiction_bound}
    Consider a $k$-interdiction problem with a feasible region $\mathcal{X} \subseteq \{0,1\}^n$, linear objective $c \in \mathbb{R}^n$, and objective deviations $\hat{c} \in \mathbb{R}^n,\hat{c}\ge0$.
    Let $\diverseSet \subseteq \mathcal{X}$ be a set of disjoint solutions, i.e. for any two distinct solutions $x^1,x^2$, there is no index $i \in \bar{n}$ such that 
    $x_i^1 = x_i^2 = 1$. Then an optimal interdiction pattern for any $k' \le k$ can be greedily computed in $\mathcal{O}(n k + n \log n)$ via Algorithm~\ref{alg:greedy_interdiction}. 
    These optimal patterns for the interdiction problem restricted to $\diverseSet$
    imply upper bounds for the respective $k'$-interdiction problems over $ \mathcal{X}$.
\end{proposition}

Effectively, this means that the solutions are disjoint with respect to the effect of interdiction actions. 
Thus, if all solutions in $\diverseSet$ have cost at most $c_{\max}$, any interdiction pattern that raises the follower's optimum above $c_{\max}$ must hit every solution in $\diverseSet$, i.e. it needs at least $|\diverseSet|$ interdictions.
This induces a sequence of upper bounds on the optimal value of the interdiction problem for multiple $k$ values. Thus, finding sets of diverse near-optimal solutions can lead to upper bounds on interdiction problems.
For a proof of this statement, as well as the specifics of Algorithm \ref{alg:greedy_interdiction}, we refer to Appendix~\ref{app:proof_interdiction}.
Conceptually, this links diverse solution sets back to established graph theory, specifically packings and coverings. 

\paragraph{Iterative Algorithms} Potentially the most promising application area of diverse solutions is iterative algorithms, where a problem is decomposed into sub- and master-problem. 
Examples of algorithms that fall into this class include \ac{BNB}, Benders decomposition, \ac{CG}, Branch-and-Price, and any cutting planes method.

There is scattered evidence that computing multiple diverse high-quality solutions may be beneficial to algorithmic performance. 
Notably, Ghoniem and Sherali propose generating complementary columns in \ac{CG}~\cite{Ghoniem2009}. For that, they first compute an optimal column, remove corresponding elements, and then continue computing columns as long as possible, see also ~\cite{AlYkoob2020}.
Essentially, this is the greedy approach to \ac{DO}, which is also considered the current best practice for \ac{CG}, see the note on complementary/orthogonal columns in Desrosiers et al.'s book on \ac{CG}~\cite{Desrosiers2026}. 
Saharidis et al. note that when computing Benders cuts, many cuts only affect a small number of variables. Instead of computing a single cut, they propose computing sets of cuts that cover the variable space, which leads to improved performance in practice~\cite{Saharidis2010}.

As we saw before, greedy approaches are often a good strategy for \ac{DO}.
Do et al. considered maximising monotone submodular functions with matroid constraints. They showed approximation guarantees in both objective value and diversity, and empirically investigate maximum vertex coverage with respect to objective-diversity trade-offs~\cite{Do2023}.

Given that the subproblems considered in many iterative algorithms are variations of fundamental graph theoretical problems, this appears to be a promising field for both theoretical and empirical work.
Similarly, in cutting plane algorithms it may be beneficial to generate multiple cutting planes at once~\cite{Coniglio2015}. 
Amaldi et al. generate coordinated cuts via multi-objective separation~\cite{Amaldi2014}.
Diversity-type criteria are thus already used in practice, e.g. parallelism filters in cut selection~\cite{Dey2018} and covering cut bundles~\cite{Saharidis2010}; what is missing is a unified understanding of when diversity among subproblem solutions pays off.
In this context, Dey and Molinaro point towards gaps in our theoretical understanding of how to do the task of selecting portfolios of cutting planes within a \ac{BNB} node~\cite{Dey2018}, a variation of a \ac{DOP}.

Given that generating multiple solutions is conceptually straightforward and the theory of
the \ac{DOP} is well established, systematically integrating diverse subproblem solutions
into standard implementations of decomposition methods is a natural next step.
As an applied research question, we lack computational evidence on when multiple structurally distinct subproblem solutions reduce iterations enough to compensate for larger master problems or cut pools.

\section{Conclusion}\label{sec:summary}
We found that \acf{DO} is done for two primary reasons: to better engage with stakeholders in practice and to improve algorithmic performance. 
In the context of stakeholder engagement, \ac{DO} turns the objective of optimisation from providing an optimal solution to providing high-quality meaningful choices, which is often understood as having solutions that are within $(1+\alpha), \alpha>0$ of the optimum and maximally diverse according to some diversity measure $D$. Alternatively, \ac{DO} can also be seen as a technique to extract the characterising features of near-optimal solution spaces, e.g. at least one employee needs to do overtime in every shift schedule.
In that sense, \ac{DO} is also part of the growing discourse on explainable optimisation~\cite{aydin2026}.

Many different metrics for diversity exist; practitioners should carefully consider the effect of metric choice on solution structures. For selection from an explicit candidate set, i.e. \acp{DOP}, minimum pairwise distance offers a good trade-off between tractability and representativeness~\cite{Parreno2021}; when solutions are given implicitly, however, \emph{MaxMin}-type requirements can make \acp{CDOP} hard whose \emph{MaxSum} variants, with repeated solutions allowed, are solvable in polynomial time, see Sections~\ref{sec:FPT} and~\ref{sec:polytimeCDOP}.
In comparison, the notion of covers has received far less attention, although it may lend itself better to quality guarantees, see the example of Proposition \ref{thm:cover_apx} for linear objectives.

Most research in this context is focused on a few fields, with energy systems modelling taking a central role. 
In comparison, \ac{DO} has received less attention in other fields that would also benefit from strong stakeholder engagement and that suffer from complex models with features that are hard to model explicitly, e.g. healthcare or generic public infrastructure planning.

Algorithmically, \ac{DO} is regularly used to manage the convergence of genetic algorithms, but it can also be used as part of iterative algorithms. We saw two examples thereof in \ac{CG} and cutting planes algorithms~\cite{Ghoniem2009,Amaldi2014}. Based on that, we conjecture that this property holds, at least empirically, for a broad range of iterative algorithms and problems. Future research might investigate diversity criteria beyond coverage for sets of Benders cuts~\cite{Saharidis2010}.

We also saw a link to optimisation under uncertainty. Here, we saw that \ac{DO} can serve as a simple heuristic for robust/stochastic problems, for which covers yield an a priori additive guarantee of $L\cdot r$, at the price of cover sizes that can grow exponentially in the dimension as $r$ decreases.
Further, we saw the potential of using \ac{DO} to compute bounds for interdiction problems, see Proposition~\ref{thm:interdiction_bound}, and how this is linked to packing and covering problems.

In the context of performing \ac{DO}, the \ac{DOP}, i.e. the selection
of diverse elements from an explicit candidate set, is a reasonably mature field of research, with current development focusing on extending existing results to constrained problems~\cite{MARTI2022_review_DO,Marti2023_book}.
If diverse near-optimal solutions have to be explicitly computed, i.e. we consider the \ac{CDOP}, the complexity thereof is dependent on the base problem, as well as the way diversity is measured.
Approximability of the base problem does not settle how well the \ac{NOSS} itself can be characterised: for knapsack, which admits an \ac{FPTAS}, deciding whether a solution is near-optimal is \coNP-complete, and counting near-optimal solutions can be hard even for problems in $\P$.
For many fundamental problems in $\P$, e.g. the computation of matroid bases, diverse variants are solvable in polynomial time under \emph{MaxSum}~\cite{HanakaEtAl2021DiverseTreesPaths}, but can become \NP-hard under \emph{MaxMin}-type requirements~\cite{FominEtAl2024DiverseCollectionsMatroidsGraphs}.

To solve \ac{DO} problems in practice, researchers often rely on \ac{MGA} techniques. We note that many of those techniques come without a guarantee that all vertices of the near-optimal polytope are eventually found, see the discussion in Turan et al.~\cite{TuranMoretBardow2026Oracle}.
In this context, \ac{ORACLE} is a good option for linear optimisation~\cite{TuranMoretBardow2026Oracle}, and Schricker et al.'s extension of \ac{MAA} is the only \ac{MGA} method designed specifically for linear problems with integrality constraints~\cite{PEDERSEN_2021,SchrickerEtAl2025ModelingAllDiscreteAlternatives}.
For mostly discrete problems, the \ac{BNB}-based algorithms of Danna et al.\ and Ahanor et al.\ are natural alternatives, as both exploit the search tree~\cite{DannaEtAl2007GeneratingMultipleMIP,AhanorMedalTrapp2024DiversiTree}, though they have not yet been
compared with \ac{MGA} methods computationally. Using a customised \emph{one-tree} algorithm requires explicit access to the \ac{BNB} tree, which most state-of-the-art solvers do not allow. The \emph{one-tree} algorithm's idea is, however, available through CPLEX’s populate procedure.

In summary, \ac{DO} is less a single field than a family of related problems that can be applied in multiple fields. However, having similar problems allows us to transfer results between graph theory, industrial engineering/operations research and computational optimisation. Identifying and exploiting these links constitutes a promising future research area.

\begin{acks}
    We thank Frank and Aneta Neumann for insightful discussions on evolutionary computation. We thank Refael Hassin for his suggestions on coverage and interdiction. We thank Sebastian Kebrich for the exchange on applications of \ac{DO}, and Tom Mucke for insights into some of the computational challenges thereof. We thank Ann-Kristin Winkens for her steadfast support.
\end{acks}

\bibliographystyle{ACM-Reference-Format}
\bibliography{literature}

\appendix
\begin{multicols}{2}
\section{List of Acronyms}
\begin{acronym}[JSONP]\itemsep0pt
\acro{BIP}[BIP]{Binary Integer Programming}
\acro{BNB}[B\&B]{Branch and Bound}
\acro{CDOP}[CDOP]{Cost-Constrained Diversity Optimisation Problem}
\acro{CE}[CE]{Counterfactual Explanation}
\acro{CG}[CG]{Column Generation}
\acro{CO}[CO]{Combinatorial Optimisation}
\acro{COP}[COP]{Combinatorial Optimisation Problem}
\acro{CP}[CP]{Constraint Programming}
\acro{EC}[EC]{Evolutionary Computation}
\acro{EDO}[EDO]{Evolutionary Diversity Optimisation}
\acro{DO}[DO]{Diversity Optimisation}
\acro{DOP}[DOP]{Diversity Optimisation Problem}
\acro{DPP}[DPP]{Determinantal Point Processes}
\acro{FPRAS}[FPRAS]{Fully Polynomial Time Randomised Approximation Scheme}
\acro{FPT}[FPT]{Fixed-Parameter Tractable}
\acro{FPTAS}[FPTAS]{Fully Polynomial Time Approximation Scheme}
\acro{HSJ}[HSJ]{Hop, Skip and Jump}
\acro{LP}[LP]{Linear Programming}
\acro{MAA}[MAA]{Modelling All Alternatives}
\acro{MGA}[MGA]{Modelling-to-Generate Alternatives}
\acro{MILP}[MILP]{Mixed-Integer Linear Programming}
\acro{MIP}[MIP]{Mixed-Integer Programming}
\acro{MOO}[MOO]{Multi-Objective Optimisation}
\acro{MST}[MST]{Minimum Spanning Tree}
\acro{NOSS}[NOSS]{Near-Optimal Solution Space}
\acro{OR}[OR]{Operations / Operational Research}
\acro{ORACLE}[ORACLE]{Optimization for the Rigorous Analysis of the Complete Landscape of Alternatives}
\acro{PTAS}[PTAS]{Polynomial Time Approximation Scheme}
\acro{QD}[QD]{Quality Diversity}
\acro{RO}[RO]{Robust Optimisation}
\acro{RCO}[RCO]{Robust Combinatorial Optimisation}
\acro{SAT}[SAT]{Boolean Satisfiability Problem}
\acro{TSP}[TSP]{Travelling Salesperson Problem}
\end{acronym}
\end{multicols}

\section{Proof of Proposition \ref{thm:cover_apx}}\label{app:proof_cover}
\begin{proof}
Since $\diverseSet$ is an $r$-cover of $Y\ni x^*$, there is $x_c\in\diverseSet$ with $d(x_c,x^*)\le r$. As $x_c$ is feasible and $x^*$ optimal, $c^\intercal x^*\le c^\intercal x_c$. Since $x_c-x^*\in\mathbb{R}^{n+m}$, the definition of the dual norm (H\"older's inequality) gives
$$ c^\intercal x_c-c^\intercal x^* = c^\intercal(x_c-x^*) \le \lVert c\rVert_*\,\lVert x_c-x^*\rVert = C_d\, d(x_c,x^*) \le C_d\, r. \qedhere $$
\end{proof}

\section{Proof of Proposition \ref{thm:interdiction_bound}}
\label{app:proof_interdiction}

We use $L[*]$ to indicate list elements, and $I(x^i) = \{j \in \bar{n}: x^i_j = 1\}$ for the set of indices where $x^i$ is non-zero. 

\begin{algorithm}
\caption{Greedy Interdiction for Disjoint Sets}\label{alg:greedy_interdiction}
\begin{algorithmic}
\Require Solution set $\diverseSet$, objective $c$, deviations $\hat{c}$, interdiction limit $k$
\State Define list $L = [(c^\intercal x^i,x^i,I(x^i)) : x^i \in \diverseSet]$
\Comment{Current cost, solution set, interdictable indices}
\State Sort $L$ in ascending order of the first tuple element, i.e. cost
\State Sort all index sets $I(x^i)$ in descending order of the respective cost deviations $\hat{c}$
\State Define results list $R=[(L[0][0],NaN)]$
\Comment{Cost of the nominal solution}
\State Set index $k' = 1$
\While{$k' \le k$}
\State Pick the first list element $L[0] = (C,x,I)$
\Comment{C is the current cost, I the remaining interdictable indices}
\If{$I = \emptyset$}
    \State Return R
\Else{}
    \State Pick first index $i_0 \in I$
    \State Delete $i_0$ from $I$
    \State Increase $C = C + \hat{c}_{i_0}$
    \State Reinsert $L[0]$ based on $C$ value
    \State Append $R$ by $(L[0][0],i_0)$
    \Comment{Current cost after interdiction, interdicted index}
    \State Increment $k' = k'+1$ 
\EndIf
\EndWhile
\State Return R
\end{algorithmic}
\end{algorithm}

\begin{proof}
First, note that since the solutions $x^i$ are disjoint, their interdiction is independent, i.e. interdicting an element only ever increases the cost of one solution $x^i$. Therefore, for each individual solution, it is always optimal to interdict an item with the highest cost-deviations. Thus, we only need to consider the sequence in which the $x^i$ are interdicted.

Second, if the current minimum-cost solution has no interdictable index left, its cost is invariant under all further
interdictions, so the current value is optimal for every larger budget; this is the termination case $I=\emptyset$.

Thus, all that remains to be shown is that greedily, i.e. by ascending order of current costs, interdicting solutions is an optimal strategy. 
We do that by contradiction.
Let $n_i$ be the number of elements interdicted in solution $x^i$ according to Algorithm~\ref{alg:greedy_interdiction}, with minimum costs $UB$.
Assume that there existed a vector $n_i'$ of interdiction numbers with $\sum_{x^i \in \diverseSet} n_i = \sum_{x^i \in \diverseSet} n'_i$, whose interdiction would lead to a better objective $UB' > UB$.  
Then that means there must be at least one solution $x^i$ with $n_i \ge 1$ for which $n_i'< n_i$, i.e. the solution got interdicted fewer times. 

Since $x^i$ was interdicted in Algorithm~\ref{alg:greedy_interdiction}, it must have had objective costs of at most $UB$ before interdiction. Thus, for $n_i'< n_i$ interdictions, the cost of $x^i$ will be at most $UB$. Since the interdiction problem is defined over the minimum of all solutions, this means $UB' \le UB$, which is a contradiction.
Clearly, since we are minimising over all solutions, adding more solutions to interdict will only lower the objective. Thus, $UB$ is indeed an upper bound for the interdiction problem over $\mathcal{X}$.

For the runtime, note that at most $k$ elements are interdicted. In  each interdiction iteration, the computational effort is dominated by reinserting interdicted list elements, which can be done in $\mathcal{O}(\lvert \diverseSet\rvert)$\footnote{Clearly, this can be improved further if an appropriate data structure is chosen. Since this is meant to be illustrative, we omit such possible improvements for the sake of simplicity.}. Additionally, we perform sorting of $L$ and its corresponding index sets, which can be done in $\mathcal{O}(\lvert \diverseSet\rvert \log~\lvert \diverseSet\rvert + n \log n)$.
Since the solutions are disjoint and
non-empty, $\lvert\diverseSet\rvert\le n$; with $k<n$ we get $\mathcal{O}(k \lvert \diverseSet\rvert + \lvert \diverseSet\rvert \log~\lvert \diverseSet\rvert + n \log n) = \mathcal{O}(n k + n \log n)$ for the total runtime.
\end{proof}
\end{document}